\documentclass[12pt,reqno]{amsart}
\usepackage{amsmath, amssymb, amsfonts, amsthm, xcolor}
\usepackage{mathtools}
\usepackage{hyperref}
\newtheorem{thm}{Theorem}[section]
\newtheorem{lem}[thm]{Lemma}
\newtheorem{prop}[thm]{Proposition}
\theoremstyle{definition}
\newtheorem{dfn}[thm]{Definition}
\newtheorem{exple}[thm]{Example}

\newtheorem{remark}[thm]{Remark}
\theoremstyle{plain}
\newtheorem{cor}[thm]{Corollary}

\numberwithin{equation}{section}
\usepackage[a4paper, top = 1.1in, bottom = 1.1in, left = 1.1in, right = 1.1in]{geometry}
\numberwithin{equation}{section}

\newcommand{\N}{\mathbb{N}}
\newcommand{\Q}{\mathbb{Q}}

\newcommand{\Z}{\mathbb{Z}}

\newcommand{\F}{\mathbb{F}}

\newcommand{\m}{\mathfrak{m}}
\newcommand{\n}{\mathfrak{n}}
\newcommand{\p}{\mathfrak{p}}

\newcommand{\mfp}{\mathfrak{p}}

\newcommand{\SL}{\mathrm{SL}}
\newcommand{\GL}{\mathrm{GL}}

\newcommand{\ord}{\mathrm{ord}}

\def\1{1\!\!1}

\newcommand{\pmat}[4]{ \begin{pmatrix} #1 & #2 \\ #3 & #4 \end{pmatrix}}

\newcommand{\psmat}[4]{\bigl( \begin{smallmatrix} #1 & #2 \\ #3 & #4 \end{smallmatrix} \bigr)}

\title[Integral basis for $\Gamma_0(\n)$ with $\deg\n=2$]{An explicit integral basis for the space of Drinfeld modular forms of level $\Gamma_0(\n)$ with $\deg\n=2$}

\author[T. Dalal]{Tarun Dalal}
\email{tarun.dalal80@gmail.com\\ tarun.dalal@math.hr}
\address{
University of Zagreb\\  
Bijeni\v{c}ka Cesta 30 \\
10000 Zagreb\\
Croatia}

\keywords{Drinfeld modular forms, Integral basis, Victor Miller basis, Hyperderivatives, Drinfeld modular curves}
\subjclass[2020]{11F52, 11G09}
\begin{document}

\begin{abstract}
In this article, we explicitly construct a basis for the space of Drinfeld modular forms of weight $k$, type $l$ for $\Gamma_0(\n)$ consisting of Drinfeld modular forms with coefficients in $\F_q[T]$, where $\n\in\F_q[T]$ is a monic polynomial of degree $2$ and $q$ is a power of an odd prime.  As a consequence, we prove the existence of a Victor Miller basis with coefficients in $\F_q[T]$. 
\end{abstract}

\maketitle

\section{Introduction}\label{Introduction}

In the theory of classical modular forms, there is an well developed algorithm for computing the basis of modular forms of any weight and any level. Whereas, in the function field setting, a basis for the space of Drinfeld modular forms for $\Gamma_0(\n)$ is known only in two cases. Let $M_{k,l}(\Gamma_0(\n))$ denote the space of Drinfeld modular forms of weight $k$, type $l$ for $\Gamma_0(\n)$. In \cite{Gek88}, Gekeler computed a basis for the case $\n=A:=\F_q[T]$. In \cite{DK2}, the authors computed a basis for the case $\deg\n=1$ and odd $q$. Moreover, in these cases a basis of the space of weakly holomorphic Drinfeld modular forms is also known (cf. \cite{Cho22}, \cite{Dal24}). Apart from these known cases, a explicit basis is not known in any other case.

The aim of this article is to construct an explicit basis for $M_{k,l}(\Gamma_0(\n))$, where $\deg\n=2$ and $q$ is odd. In particular, the basis we construct has coefficients in $A$ and using these this basis we prove the existence of a Victor Miller basis for this space.

 Before stating our main results, we set up some notations.
\subsection{Notations}
Throughout the article, we fix to use the following notations. Let $p$ be an odd prime and $q=p^{s'}$ for some $s'\in\N$. Let $\F_q$ denote the finite field of order $q$. We set $A:=\F_q[T]$ and $K:=\F_q(T)$. Let $K_\infty=\F_q((\frac1T))$ be the completion of $K$ with respect to the infinite place $\infty$ (corresponding to $\frac1T$-adic valuation) and the completion of an algebraic closure of $K_\infty$ is denoted by $C$.
\begin{itemize}
\item Let $A_+$ denote the set of monic polynomials in $A$. For $a\in A$, we write $|a|:=q^{\deg a}$, and we set $[1]:=T^q-T$.
\item For a monic polynomial $\n\in A$ of positive degree, we define the congruence subgroup $\Gamma_0(\n)$ of $\GL_2(A)$ by $\big\{\psmat{a}{b}{c}{d}\in\GL_2(A):c\in(\n)\big\}$, and we put $W_\n:=\psmat{0}{-1}{\n}{0}$.
\item Let $R$ be a ring such that $A\subseteq R\subseteq C$.
\end{itemize}
It is well known that the matrix $W_\n=\psmat{0}{-1}{\n}{0}$ normalizes $\Gamma_0(\n)$, and defines an involution on $M_{k,l}(\Gamma_0(\n))$ (cf. \cite{Sch97}, \cite{DK1}). Note that the Drinfeld modular curve $X_0(\n)$ corresponding to $\Gamma_0(\n)$ has genus zero if and only if $\deg \n\leq 2$ (cf. \cite{Sch97}). We will use this genus zero property for computing an explicit basis of $M_{k,l}(\Gamma_0(\n))$.

\subsection{Statements of the main results}
In \cite{Gek88}, Gekeler defined a function $E$ on the Drinfeld upper half-plane $\Omega$, which is analogous to the Eisenstein series of weight $2$ over $\Q$ (cf. Example \ref{construction of E}). It is well known that the Eisenstein series $E_2$ of weight $2$ for $\SL_2(\Z)$ is not a modular form, but for any integer $N>1$, the function $E_2(z)-NE_2(Nz)$ is a modular form of weight $2$ for $\Gamma_0(N)$. Similarly, the function $E$ is not modular, but for any monic polynomial $\n\in A$ of positive degree, the function
$$
E_\n(z):=E(z)-\n E(\n z)
$$
is a Drinfeld modular form of weight $2$, type $1$ for $\Gamma_0(\n)$ (cf. \cite[Proposition 3.3]{DK1} and \cite[\S1.1.5]{Per17} for prime $\n$, and the proof for the general case is analogues to the prime case). Moreover, the $u$-expansion of $E_\n$ at $\infty$ belongs to $u+u^2A[[u]]$ (cf. Proposition \ref{En is modular}(c)). Let $h$ be the Drinfeld cusp form of weight $q+1$, type $1$ for $\GL_2(A)$  (cf. \cite{Gek88} or Example \ref{Poincare series h}).

We now consider the case $\deg\n=2$. In this case, the Drinfeld modular curve $X_0(\n)$ has genus $0$ (cf. \cite[\S1]{Sch97}). We write $\n=T^2+\nu_1T+\nu_0$ with $\nu_1,\nu_0\in\F_q$, and let $\n'=2T+\nu_1$ be the derivative of $\n$. Then exactly one of the following cases occurs:
\begin{enumerate}
\item[(I)] $\n$ is irreducible,
\item[(II)] $\n=\n_1\n_2$, where $\n_i=T-c_i$ with $c_1,c_2\in\F_q$ and $c_1\ne c_2$,
\item[(III)] $\n=\n_1^2$, where $\n_1=T-c$ with $c\in\F_q$.
\end{enumerate}
We refer to them as Case (I), Case (II) and Case (III), respectively. In Case (I), we fix $\alpha\in\F_{q^2}$ such that $\n(\alpha)=0$, and we can write $\n=(T-\alpha)(T-\alpha^q)$.

For $k\equiv 2l\pmod{q-1}$ with $0\le l\le q-2$, we define
\begin{equation}
\label{definition of Nkl}
N_{k,l}:=\begin{cases}
k+2\Big\lfloor\dfrac{k-(q+1)l}{q^2-1}\Big\rfloor, & \text{in Case (I)},\\[8pt]
\dfrac{(q+1)k-4l}{q-1}, & \text{in Case (II)},\\[8pt]
\dfrac{qk-2l}{q-1}, & \text{in Case (III)}.
\end{cases}
\end{equation}
Our main result is the following (cf. Theorem \ref{integral basis in text} for more general statement):

\begin{thm}\label{integral basis intro}
Let $\n\in A$ be a monic polynomial of degree $2$ and $k\ge2$. Then there exist explicitly computable functions $f_{k,l},j_\n$ such that for any ring $R$ with $A\subseteq R\subseteq C$, the $R$-module $M_{k,l}(\Gamma_0(\n))_R$ of Drinfeld modular forms with coefficients in $R$ is free, and the set $\{f_{k,l}j_\n^{\,i}:0\le i\le N_{k,l}\}$ forms a basis for $M_{k,l}(\Gamma_0(\n))_R$. Moreover, the $u$-expansion of $f_{k,l}j_\n^{\,i}$ at $\infty$ is of the form $\pm u^{\,l+(q-1)(N_{k,l}-i)}+\cdots$. In particular, $\dim_CM_{k,l}(\Gamma_0(\n))=N_{k,l}+1$.
\end{thm}

As an immediate consequence of Theorem \ref{integral basis intro}, we also obtain a Victor Miller basis with coefficients in $A$ for $M_{k,l}(\Gamma_0(\n))$ (cf. Corollary \ref{Victor Miller basis with coefficients in A}). We construct the function $j_\n$ in Proposition \ref{function jn} and $f_{k,l}$ in Definition \ref{definition of fkl}.

We now discuss the main ingredient of the proof of Theorem \ref{integral basis intro}. To construct the basis, we need the orders of vanishing of the functions $E_\n$, $h(\n z)$ and $j_\n$ at all cusps and at all points of $\Omega$. Since $h$ has no zeros on $\Omega$, the functions $h(\n z)$ and $j_\n$ have no zeros or poles on $\Omega$, so we only need their orders of vanishing at the cusps (cf. Lemma \ref{orders of En h and h(nz)} and Proposition \ref{function jn}). However, it is not easy to determine the zeros of $E_\n$ in $\Omega$. For $\n=T$, the relation $E_T^{\,q-1}=\Delta_W\Delta_T$ (cf. \cite[Proposition 4.3]{DK2}) is one of the main ingredients in the study of Drinfeld modular forms for $\Gamma_0(T)$ in \cite{DK2} and \cite{Dal24}, where $\Delta_W,\Delta_T$ are certain Drinfeld modular forms of weight $q-1$, type $0$ for $\Gamma_0(T)$ (cf. \cite[(4.1)]{DK2}). Using \cite[Proposition 4.3]{DK2}, it is easy to check that
\begin{equation}\label{level T relation E_T and hT}
E_T^{\,q+1}=h(z)h(Tz),
\end{equation}
and hence $E_T$ is non-zero on $\Omega$. For constructing a basis for $\deg\n=2$, we first need to generalize \eqref{level T relation E_T and hT} to $\deg \n=2$. Since this relation may be useful for higher levels, we decided to include the proof for any general level. 

\begin{thm}[Theorem \ref{q-th power theorem in text} in text]\label{q-th power theorem intro}
Let $\n\in A$ be a monic polynomial of positive degree. Then there exists a unique modular function $G_\n$ for $\Gamma_0(\n)$ such that
$$
E_\n^{\,q+1}=h(z)\,h(\n z)\,G_\n^{\,q}.
$$
Moreover, $G_\n$ is holomorphic on $\Omega$ and $G_\n(W_\n z)=G_\n(z)$. In particular, the order of vanishing of $E_\n$ at any point of $\Omega$ is divisible by $q$.
\end{thm}

When $\deg\n=2$, we compute the modular function $G_\n$ explicitly. 
As a consequence, we determine the orders of vanishing of $E_\n$ at all points of $\Omega$. 
As another consequence of this computation of $G_\n$, we compute a model of the modular curve $X_0^1(\n)$ (when $\n$ is degree 2 and irreducible), which was proposed in \cite{FHP25} (cf. Corollary \ref{model of X01}).

\section{Preliminaries}\label{Preliminaries}

In this section, we recall some basic theory of Drinfeld modular forms (cf. \cite{Gek86a}, \cite{Gek88}, \cite{GR96}, \cite{Gos80} for more details).

\subsection{Drinfeld modular forms}
Let $L=\tilde{\pi} A\subseteq C$ be the $A$-lattice of rank $1$, corresponding to the rank $1$ Drinfeld module given by $\rho_T=TX+X^q$, which is also known as the Carlitz module, where $\tilde{\pi}\in K_\infty(\sqrt[q-1]{-T})$ is defined up to a $(q-1)$-th root of unity. For $a\in A$, we write $\rho_a(X)=\sum_{i=0}^{\deg a}\ell_i(a)X^{q^i}$. For any degree $2$ monic polynomial $\n=T^2+\nu_1T+\nu_0\in A$, an easy computation shows that
\begin{equation}\label{Carlitz module of n}
\rho_\n(X)=\n X+\ell_1(\n)X^q+X^{q^2},\qquad \text{where }\ \ell_1(\n)=T^q+T+\nu_1 .
\end{equation}
Let $e_L(z):=z\prod_{0\ne\lambda\in L}(1-\frac z\lambda)$ be the exponential function attached to the lattice $L$. Then $e_L(az)=\rho_a(e_L(z))$ for $a\in A$. Let $u(z):=\frac1{e_L(\tilde{\pi} z)}$. For $a\in A_+$, we have
$$
u_a(z):=u(az)=\frac{u^{|a|}}{f_a(u)},
$$
where $f_a(X):=X^{|a|}\rho_a(1/X)\in A[X]$. Note that $f_a(X)$ is a polynomial in $X^{q-1}$ with constant term $1$. The Drinfeld upper half-plane $\Omega=C-K_\infty$ has a rigid analytic structure and the group $\GL_2(K_\infty)$ acts on $\Omega$ via fractional linear transformations.

\begin{dfn}\label{Definition of modular forms for level n}
Let $\Gamma\subseteq\GL_2(A)$ be a congruence subgroup, $k\in\Z$ and $l\in\Z/(q-1)\Z$. A rigid holomorphic function $f:\Omega\to C$ is said to be a Drinfeld modular form of weight $k$, type $l$ for $\Gamma$ if
\begin{enumerate}
\item $f(\gamma z)=(\det\gamma)^{-l}(cz+d)^kf(z)$ for all $\gamma=\psmat{a}{b}{c}{d}\in\Gamma$,
\item $f$ is holomorphic at the cusps of $\Gamma$. 
\end{enumerate}
The space of Drinfeld modular forms of weight $k$, type $l$ for $\Gamma$ is denoted by $M_{k,l}(\Gamma)$.
\end{dfn}

If we replace ``holomorphic'' by ``meromorphic'' in Definition \ref{Definition of modular forms for level n}, then we get the notion of a meromorphic Drinfeld modular form. A meromorphic Drinfeld modular form of weight $0$, type $0$ for $\Gamma$ is called a modular function for $\Gamma$. The modular functions for $\Gamma$ form the function field of the smooth projective curve $X_\Gamma$, which is the compactification of $\Gamma\char`\\ \Omega$ (cf. \cite{Gek86a}). For $\Gamma=\Gamma_0(\n)$, we write $X_0(\n)$ for $X_\Gamma$ and $Y_0(\n):=\Gamma_0(\n)\char`\\ \Omega$. {For a non-zero modular function $\phi$ for $\Gamma_0(\n)$ and a point $P$ of $X_0(\n)$, we denote by $v_P(\phi)$ the valuation of $\phi$ at $P$, i.e., the order of $\phi$ at $P$ as a function on the curve $X_0(\n)$, and we write $\mathrm{div}(\phi):=\sum_Pv_P(\phi)[P]$ for the divisor of $\phi$. We say that $\phi$ has a zero (resp., a pole) of multiplicity $n\ge1$ at $P$ if $v_P(\phi)=n$ (resp., $v_P(\phi)=-n$), and a zero or a pole of multiplicity $1$ is called simple. The relation between $v_P$ and the order of vanishing defined below is explained in \S\ref{subsection cusps and elliptic points}.}

It is well known that if $k\not\equiv2l\pmod{q-1}$, then $M_{k,l}(\Gamma_0(\n))=\{0\}$. So, without loss of generality, we assume that $k\equiv2l\pmod{q-1}$. Henceforth, we always assume that $k\in\Z$ and $l\in\Z/(q-1)\Z$ such that $k\equiv2l\pmod{q-1}$. Let $0\le l\le q-2$ be a lift of $l\in\Z/(q-1)\Z$. By abuse of notation, we continue to write $l$ for the integer as well as its class. Note that, since $q$ is odd, the necessary condition $k\equiv2l\pmod{q-1}$ implies that $k$ is even.

 Any $x\in K_\infty^\times$ has the unique expression $x=\zeta_x\big(\frac1T\big)^{v_\infty(x)}u_x$, where $\zeta_x\in\F_q^\times$ and $v_\infty(u_x-1)>0$ ($v_\infty$ is the valuation at $\infty$). For $\gamma=\psmat{a}{b}{c}{d}\in\GL_2(K_\infty)$ and a function $f:\Omega\to C$, we define
\begin{equation}\label{slash operator}
(f|_{k,l}\gamma)(z):=\zeta_{\det\gamma}^{\,l}\Big(\frac{\det\gamma}{\zeta_{\det\gamma}}\Big)^{k/2}(cz+d)^{-k}f(\gamma z)
\end{equation}
(cf. \cite[Page 23]{Vin14}). Note that, for any $\gamma\in \Gamma_0(\n)$,
$\det\gamma=\zeta_{\det(\gamma)}$. Hence, for $f\in M_{k,l}(\Gamma_0(\n))$, we have $f|_{k,l} \gamma = f$ for all $\gamma\in \Gamma_0(\n)$. 


For simplicity, we write $f|\gamma$ instead of $f|_{k,l}\gamma$ if the weight $k$ and the type $l$ of $f$ are clear from the context.

For a ring $R'\subseteq C$, we denote by $R'[[u]]$ (resp., $R'((u))$) the ring of formal power series (resp., formal Laurent series) in $u$. Similarly, we define $R'[[u^m]]$ and $R'((u^m))$ for $m\in\N$. We write $\mathcal{O}(u^m)$ for a series in $C((u))$ all of whose exponents are at least $m$.

It is well known that every meromorphic Drinfeld modular form $f$ of weight $k$, type $l$ for $\Gamma_0(\n)$ has a $u$-expansion $f=\sum_ia_f(i)u^i\in C((u))$ at $\infty$ with $a_f(i)=0$ if $i\not\equiv l\pmod{q-1}$. In particular, the $u$-expansion of a modular function for $\Gamma_0(\n)$ belongs to $C((u^{q-1}))$. 
Throughout the article, we use the following notion of the order of vanishing. Let $f\ne0$ be a meromorphic Drinfeld modular form of weight $k$, type $l$ for $\Gamma_0(\n)$. For $\tau\in\Omega$, the order of vanishing of $f$ at $\tau$, denoted by $\ord_\tau f$, is the order of $f$ at $\tau$ as a meromorphic function on $\Omega$, i.e., the integer $n$ such that $f(z)=(z-\tau)^ng(z)$ near $\tau$, where $g$ is holomorphic and non-zero at $\tau$. Since $f(\gamma z)=(\det\gamma)^{-l}(cz+d)^kf(z)$ for $\gamma=\psmat{a}{b}{c}{d}\in\Gamma_0(\n)$, we have $\ord_{\gamma\tau}f=\ord_\tau f$. The order of vanishing of $f$ at the cusp $\infty$, denoted by $\ord_\infty f$, is the smallest $i$ with $a_f(i)\ne0$. More generally, for a meromorphic function $g$ on $\Omega$ which has a $u$-expansion $g=\sum_ib_iu^i\in C((u))$ at $\infty$, we write $\ord_\infty g$ for the smallest $i$ with $b_i\ne0$. The order of vanishing $\ord_xf$ of $f$ at the other cusps $x$ is defined in \S\ref{subsection cusps and elliptic points}. For a cusp or a point $P\in\Omega$, we say that $f$ vanishes at $P$ (resp., vanishes $n$ times at $P$, resp., has a pole at $P$) if $\ord_Pf>0$ (resp., $\ord_Pf=n$, resp., $\ord_Pf<0$).

We define $M_{k,l}(\Gamma_0(\n))_R$ to be the space of Drinfeld modular forms $f$ of weight $k$, type $l$ for $\Gamma_0(\n)$ such that the $u$-expansion of $f$ at $\infty$ belongs to $R[[u]]$ (or we simply say ``with coefficients in $R$'').

We now introduce the $\Theta$-operator, which is an analogue of the Ramanujan's $\Theta$-operator. It is defined as (cf. \cite[(8.5)]{Gek88})
$$
\Theta:=\frac1{\tilde{\pi}}\frac{d}{dz}=-u^2\frac{d}{du}.
$$
In particular, $\Theta u=-u^2$. For a meromorphic function $F$ on $\Omega$ and $\gamma=\psmat{a}{b}{c}{d}\in\GL_2(K_\infty)$, we have $\frac{d}{dz}(\gamma z)=\det\gamma\,(cz+d)^{-2}$ and
\begin{equation}\label{chain rule for Theta}
\Theta\big(F(\gamma z)\big)=\det\gamma\,(cz+d)^{-2}\,(\Theta F)(\gamma z).
\end{equation}
{For example, $\Theta\big(F(xz)\big)=x\,(\Theta F)(xz)$ for $x\in K_\infty^\times$ and $\Theta\big(F(z+\beta)\big)=(\Theta F)(z+\beta)$ for $\beta\in K_\infty$.}

\subsection{Some important functions}
We now give some examples of Drinfeld modular forms. 

\begin{exple}[\cite{Gek88}]\label{Poincare series h}
For $z\in\Omega$, the function
$$
h(z):=\sum_{\gamma=\psmat{a}{b}{c}{d}\in U\char`\\ \GL_2(A)}\frac{\det\gamma\cdot u(\gamma z)}{(cz+d)^{q+1}}
$$
is a Drinfeld cusp form of weight $q+1$, type $1$ for $\GL_2(A)$, where $U=\big\{\psmat{*}{*}{0}{1}\in\GL_2(A)\big\}$ (cf. \cite[(5.11), (5.13)]{Gek88}). The function $h$ has the product expansion
\begin{equation}\label{product expansion of h}
h=-u\prod_{a\in A_+,\ \deg a\ge1}f_a(u)^{q^2-1}
\end{equation}
(cf. \cite[(9.1), (9.2)]{Gek88}). In particular, $h\in-u\big(1+u^{q-1}A[[u^{q-1}]]\big)$. More generally, for every $a\in A_+$, we have
\begin{equation}\label{u-expansion of h(az)}
h(az)\in-u^{|a|}\big(1+u^{q-1}A[[u^{q-1}]]\big)
\end{equation}
(cf. \cite[(6.2), (9.2)]{Gek88}). In particular, $h(\n z)\in-u^{|\n|}\big(1+u^{q-1}A[[u^{q-1}]]\big)$ for every $\n\in A_+$. Moreover, we have
\begin{equation}\label{precise u-expansion of h}
h=-u\big(1-u^{(q-1)^2}+[1]u^{q(q-1)}\big)^{-1}\big(1+\mathcal{O}(u^{(2q+1)(q-1)})\big),
\end{equation}
where $1-u^{(q-1)^2}+[1]u^{q(q-1)}=\prod_{a\in A_+,\ \deg a=1}f_a(u)$ (cf. \cite[(10.2), (10.4)]{Gek88}). The function $\Delta:=-h^{q-1}$ is the discriminant function (cf. \cite[\S9]{Gek88}), and $\Delta$ (hence $h$) has no zeros on $\Omega$ (cf. \cite[(5.15)]{Gek88}).
\end{exple}

\begin{exple}[\cite{Gos80}, \cite{Gek88}]\label{Eisenstein series g1 and j}
Let $d\in\N$. For $z\in\Omega$, the function
\begin{equation*}
g_d(z):=(-1)^{d+1}\tilde{\pi}^{1-q^d}L_d\sum_{\substack{a,b\in A\\(a,b)\ne(0,0)}}\frac{1}{(az+b)^{q^d-1}}
\end{equation*}
is a Drinfeld modular form of weight $q^d-1$, type $0$ for $\GL_2(A)$, where $L_d:=(T^q-T)\cdots(T^{q^d}-T)$ is the least common multiple of all monic polynomials of degree $d$ (cf. \cite[(6.8)]{Gek88}). The $u$-expansion of $g_d$ at $\infty$ belongs to $1+u^{q-1}A[[u^{q-1}]]$ (cf. \cite[(6.9), (6.10)]{Gek88}). For $d=1$, we have
$$
g_1=1-[1]\sum_{a\in A_+}u_a^{\,q-1}
$$
(cf. \cite[(6.4), (6.8)]{Gek88}). The discriminant function $\Delta=-h^{q-1}$ (cf. Example \ref{Poincare series h}) has the product expansion
$$
\Delta=-u^{q-1}\prod_{a\in A_+,\ \deg a\ge1}f_a(u)^{(q^2-1)(q-1)}\in-u^{q-1}\big(1+u^{q-1}A[[u^{q-1}]]\big)
$$
(cf. \cite[(6.1)]{Gek88}). Therefore the modular invariant $j:=g_1^{q+1}/\Delta$ for $\GL_2(A)$ satisfies $j\in-u^{1-q}\big(1+u^{q-1}A[[u^{q-1}]]\big)$.
\end{exple}

\begin{exple}[\cite{Gek88}]\label{construction of E}
In \cite{Gek88}, Gekeler defined the function
$$
E(z):=\frac1{\tilde{\pi}}\sum_{a\in A_+}\sum_{b\in A}\frac{a}{az+b},
$$
which is analogous to the Eisenstein series of weight $2$ over $\Q$. The function $E$ is not modular, and its $u$-expansion at $\infty$ is given by $E=\sum_{a\in A_+}a\,u_a\in u\big(1+u^{q-1}A[[u^{q-1}]]\big)$ (cf. \cite[(8.2)]{Gek88}). More generally, for every $a\in A_+$, we have
\begin{equation}\label{u-expansion of E(az)}
E(az)\in u^{|a|}\big(1+u^{q-1}A[[u^{q-1}]]\big)
\end{equation}
(cf. \cite[(6.2), (8.2)]{Gek88}). Moreover, we have
\begin{equation}\label{precise u-expansion of E}
E=u\big(1+[1]u^{q(q-1)}\big)\big(1-u^{(q-1)^2}+[1]u^{q(q-1)}\big)^{-1}\big(1+\mathcal{O}(u^{(2q+1)(q-1)})\big)
\end{equation}
(cf. \cite[(10.2), (10.5)]{Gek88}). Gekeler also showed that $\Theta\Delta=E\Delta$ (cf. \cite[(8.2)]{Gek88}) and $\Theta E=-E^2$ (cf. \cite[(8.6)]{Gek88}). Since $\Delta=-h^{q-1}$, we have $\Theta\Delta=-(q-1)h^{q-2}\Theta h=h^{q-2}\Theta h$. By comparing this with $\Theta\Delta=E\Delta=-Eh^{q-1}$, we obtain (cf. \cite[(2)]{BP08})
\begin{equation}\label{Theta E and Theta h}
\Theta E=-E^2\quad\text{and}\quad \Theta h=-E\,h .
\end{equation}
\end{exple}


We now note some useful results.
\begin{prop}\label{En is modular}
Let $\n\in A_+$ be non constant and $H(z):=h(z)/h(\n z)$.
\begin{enumerate}
\item[(a)] The function $h(\n z)$ belongs to $M_{q+1,1}(\Gamma_0(\n))$, and $H$ is a modular function for $\Gamma_0(\n)$ which has no zeros or poles on $\Omega$. Moreover, the $u$-expansion of $H$ at $\infty$ belongs to $u^{1-|\n|}\big(1+u^{q-1}A[[u^{q-1}]]\big)$.
\item[(b)] We have $\Theta H=-E_\n\cdot H$. More generally, for every $\gamma\in\GL_2(K_\infty)$ we have
\begin{equation}\label{Theta of H(gamma z)}
\Theta\big(H(\gamma z)\big)=-(E_\n|_{2,1}\gamma)(z)\cdot H(\gamma z).
\end{equation}
\item[(c)] We have $E_\n\in M_{2,1}(\Gamma_0(\n))$ and $E_\n\in u+u^2A[[u]]$.
\item[(d)] We have $h|W_\n=\n^{(q+1)/2}h(\n z)$ and $h(\n z)|W_\n=\n^{-(q+1)/2}h(z)$. Consequently, $H(W_\n z)=\n^{q+1}/H(z)$ and $E_\n|W_\n=-E_\n$.
\end{enumerate}
\end{prop}

\begin{proof}
(a) This follows from the fact that $h,h(\n z)\in M_{q+1,1}(\Gamma_0(\n))$ and they have no zeros or poles in $\Omega$. The $u$-expansion of $H$ follows from \eqref{u-expansion of h(az)}.

(b) By \eqref{Theta E and Theta h} and \eqref{chain rule for Theta}, we have $\Theta\big(h(\n z)\big)=-\n E(\n z)h(\n z)$. Hence, $\Theta H=\big(-E(z)+\n E(\n z)\big)H=-E_\n\cdot H$. Now \eqref{Theta of H(gamma z)} follows from \eqref{chain rule for Theta}, since $\det\gamma\,(cz+d)^{-2}E_\n(\gamma z)=(E_\n|_{2,1}\gamma)(z)$.

(c) The proof is similar to \cite[Proposition 3.3]{DK1}, so we leave it to the reader.

(d) Let $S:=\psmat{0}{-1}{1}{0}$. Since $W_\n z=S(\n z)$, $\n W_\n z=Sz$ and $h(Sz)=z^{q+1}h(z)$, we get $h(W_\n z)=(\n z)^{q+1}h(\n z)$ and $h(\n W_\n z)=z^{q+1}h(z)$. Since $\det W_\n=\n\in A_+$ and the automorphy factor of $W_\n$ is $\n z$, the formulas for $h|W_\n$ and $h(\n z)|W_\n$ follow from the definition of the slash operator, and we get $H(W_\n z)=\n^{q+1}/H(z)$. By applying $\Theta$ to this equality and using (b), we get
$$
-(E_\n|W_\n)\,H(W_\n z)=-\n^{q+1}H^{-2}\,\Theta H=\n^{q+1}H^{-1}E_\n=E_\n\,H(W_\n z),
$$
i.e., $E_\n|W_\n=-E_\n$.
\end{proof}

\subsection{Hyperderivatives}
For a holomorphic function $f$ on an open subset of $\Omega$, the hyperderivatives $\mathcal{D}_nf$ $(n\ge0)$ of $f$ are defined by the Taylor expansion
$$
f(z+\epsilon)=\sum_{n\ge0}(\mathcal{D}_nf)(z)\,\epsilon^n\qquad(\epsilon\in C,\ |\epsilon|\text{ small})
$$
(cf. \cite[\S3.1]{BP08}, \cite{US98}, \cite[\S4]{BVdV26}). By comparing the coefficients of $\epsilon^n$ in $(fg)(z+\epsilon)=f(z+\epsilon)g(z+\epsilon)$ and in $f\big(x(z+\epsilon)\big)=\sum_n(\mathcal{D}_nf)(xz)\,x^n\epsilon^n$, we get 
\begin{equation}\label{Leibniz rule}
\mathcal{D}_n(fg)=\sum_{i+j=n}\mathcal{D}_if\cdot\mathcal{D}_jg\quad\text{and}\quad \mathcal{D}_n\big(f(xz)\big)=x^n(\mathcal{D}_nf)(xz)\ \ (x\in K_\infty^\times)
\end{equation}
(cf. \cite[(15), Lemma 3.3]{BP08}, \cite[Proposition 4.2]{BVdV26}). Following \cite{BP08}, we define $D_n:=(-\tilde{\pi})^{-n}\mathcal{D}_n$. The operators $D_n$ satisfy the same rules \eqref{Leibniz rule}, with $D_1=-\Theta$. We now recall the following result of Bosser and Pellarin.

\begin{thm}[{\cite[Theorem 4.1(i), (iii)]{BP08}}]\label{Bosser Pellarin theorem}
For $0\le n\le q-1$, we have $D_nE=E^{n+1}$ and $D_nh=E^n h$.
\end{thm}

For an integer $N$ and $k\ge0$, let $\binom Nk\in\Z$ be the coefficient of $X^k$ in $(1+X)^N\in\Z[[X]]$. We use the same symbol for its image in $\F_p\subseteq C$.

\begin{lem}\label{hyperderivatives of powers of u}
\begin{enumerate}
\item[(a)] Let $i\in\Z$ with $q\nmid i$, and let $k\in\{1,\dots,q-1\}$ with $k\equiv-i\pmod q$. Then $\binom{-i}{k}\equiv1\pmod p$.
\item[(b)] For {$i\ge0$} and $0\le k\le q-1$, we have $\mathcal{D}_k(u^i)=\binom{-i}{k}\tilde{\pi}^{\,k}u^{i+k}$.
\item[(c)] Let $F$ be a holomorphic function on $\Omega$ such that $F(z+b)=F(z)$ for all $b\in A$, and let {$F=\sum_{i\ge0}c_iu^i$} be the expansion of $F$ at $\infty$. If $\mathcal{D}_kF=0$ for $1\le k\le q-1$, then $c_i=0$ whenever $q\nmid i$.
\end{enumerate}
\end{lem}

\begin{proof}
(a) We write $-i=mq+k$ with $m\in\Z$. Since $(1+X)^q=1+X^q$ in $\F_p[[X]]$, we have $(1+X)^{-i}=(1+X^q)^m(1+X)^k$ in $\F_p[[X]]$. Note that $(1+X^q)^m$ is of the form $1+X^q(\cdots)$. Hence the coefficient of $X^k$ in $(1+X)^{-i}$ is equal to the coefficient of $X^k$ in $(1+X)^k$, which is $1$, since $k<q$.

(b) {This follows from \cite[Lemma 3.5]{BP08}: for $1\le k\le q-1$, only the term with $r=k$ contributes to the formula there, since $q^{i_1}+\cdots+q^{i_r}=k<q$ forces $i_1=\cdots=i_r=0$ (note that $D_k=(-\tilde{\pi})^{-k}\mathcal{D}_k$ and $\binom{-i}{k}=(-1)^k\binom{i+k-1}{k}$).

(c) For $z$ near $\infty$, we have $F(z+\epsilon)=\sum_{i\ge0}c_i\,u(z+\epsilon)^i$. By (b), by comparing the coefficients of $\epsilon^k$, we get
$$
\mathcal{D}_kF=\tilde{\pi}^{\,k}\sum_{i\ge0}\binom{-i}{k}c_i\,u^{i+k}\qquad(0\le k\le q-1).
$$
Now let $i\ge0$ with $q\nmid i$, and choose $k\in\{1,\dots,q-1\}$ with $k\equiv-i\pmod q$. Since $\mathcal{D}_kF=0$, all the coefficients of the above $u$-expansion vanish. In particular, the coefficient of $u^{i+k}$, which is $\tilde{\pi}^{\,k}\binom{-i}{k}c_i$, is zero. Since $\tilde{\pi}\ne0$ and $\binom{-i}{k}\equiv1\pmod p$ by (a), we get $c_i=0$.}
\end{proof}

We now record a useful lemma about $q$-th powers of modular functions.

\begin{lem}\label{q-th root of modular functions}
Let $\n\in A_+$, and let $\phi$ be a modular function for $\Gamma_0(\n)$ such that the $u$-expansion of $\phi$ at $\infty$ belongs to $C((u^q))$. Then there exists a unique modular function $\psi$ for $\Gamma_0(\n)$ such that $\phi=\psi^q$.
\end{lem}

\begin{proof}
Let $\mathcal{K}$ be the function field of $X_0(\n)$ and $\mathcal{K}^q:=\{\psi^q:\psi\in\mathcal{K}\}$. By \cite[\S1]{Sch97}, $\mathcal{K}$ is a finite separable extension of $C(j)$. Since $C(j)\subseteq\mathcal{K}^q(j)\subseteq\mathcal{K}$, the extension $\mathcal{K}/\mathcal{K}^q(j)$ is separable, and it is also purely inseparable (every $\psi\in\mathcal{K}$ is a root of $X^q-\psi^q$). Hence $\mathcal{K}=\mathcal{K}^q(j)=\mathcal{K}^q(t)$, where $t:=1/j$. Since $t^q\in\mathcal{K}^q$, we can write $\phi=\sum_{i=0}^{q-1}a_i^q\,t^i$ with $a_i\in\mathcal{K}$.

We now consider the $u$-expansions at $\infty$. By Example \ref{Eisenstein series g1 and j}, we have $t\in-u^{q-1}\big(1+u^{q-1}C[[u^{q-1}]]\big)$. Hence the Laurent series in $t$ are exactly the Laurent series in $u^{q-1}$, i.e., $C((t))=C((u^{q-1}))$, and similarly $C((t^q))=C((u^{q(q-1)}))$. The $u$-expansion of $\phi$ belongs to $C((u^{q-1}))$ and, by assumption, it also belongs to $C((u^q))$. Therefore it belongs to $C((u^{q(q-1)}))=C((t^q))$. The $u$-expansion of each $a_i$ belongs to $C((u^{q-1}))=C((t))$, and hence the $u$-expansion of $a_i^q$ belongs to $C((t))^q=C((t^q))$ (here we use $C=C^q$). By splitting a Laurent series in $t$ according to its exponents modulo $q$, we get $C((t))=\bigoplus_{i=0}^{q-1}C((t^q))\,t^i$. By comparing the components of $\phi=\sum_{i=0}^{q-1}a_i^q\,t^i$ in this decomposition, we get $a_i^q=0$, i.e., $a_i=0$ for $1\le i\le q-1$. Thus $\phi=a_0^q$. If $\phi=\psi^q$ for some $\psi\in\mathcal{K}$, then $(\psi-a_0)^q=0$, hence $\psi=a_0$. This proves the uniqueness.
\end{proof}

\section{Proof of Theorem \ref{q-th power theorem intro}}\label{Proof of q-th power theorem}

In this section, we prove Theorem \ref{q-th power theorem intro}. Let us recall the statement of this theorem for the convenience of the reader.

\begin{thm}\label{q-th power theorem in text}
Let $\n\in A_+$ be a non constant polynomial. Then there exists a unique modular function $G_\n$ for $\Gamma_0(\n)$ such that $E_\n^{\,q+1}=h(z)\,h(\n z)\,G_\n^{\,q}$. Moreover, $G_\n$ is holomorphic on $\Omega$ and $G_\n(W_\n z)=G_\n(z)$. In particular, the order of vanishing of $E_\n$ at any point of $\Omega$ is divisible by $q$.
\end{thm}

\begin{proof}
Let $E_1:=E(z)$ and $E_2:=\n E(\n z)$. We define
$$
F:=\frac{E_\n}{h(z)h(\n z)}\quad\text{and}\quad S_k:=\sum_{i+j=k}E_1^iE_2^j=E_1^k+E_1^{k-1}E_2+\cdots+E_2^k\quad(k\ge0).
$$
Since $h,h(\n z)$ have no zeros on $\Omega$, the function $F$ is holomorphic on $\Omega$. By Proposition \ref{En is modular}(c) and \eqref{u-expansion of h(az)}, we have $F\in u^{-|\n|}\big(1+uA[[u]]\big)$. 

We first show that $D_kF=0$ for $1\le k\le q-1$. Let $0\le k\le q-1$. By Theorem \ref{Bosser Pellarin theorem}, we have $D_kE_1=E_1^{k+1}$ and $D_kh=E_1^kh$. By \eqref{Leibniz rule} and Theorem \ref{Bosser Pellarin theorem}, we get
\begin{gather*}
D_k\big(h(\n z)\big)=\n^k(D_kh)(\n z)=\n^kE(\n z)^kh(\n z)=E_2^kh(\n z),\\
D_kE_2=\n\cdot\n^k(D_kE)(\n z)=\n^{k+1}E(\n z)^{k+1}=E_2^{k+1}.
\end{gather*}
Now by \eqref{Leibniz rule} we have
$$
D_k\big(h(z)h(\n z)\big)=\sum_{i+j=k}D_ih\cdot D_j\big(h(\n z)\big)=\sum_{i+j=k}E_1^ih(z)\cdot E_2^jh(\n z)=h(z)h(\n z)\,S_k .
$$
Using $x^{k+1}-y^{k+1}=(x-y)\sum_{i+j=k}x^iy^j$, we  get
$$
D_kE_\n=D_kE_1-D_kE_2=E_1^{k+1}-E_2^{k+1}=(E_1-E_2)\,S_k=E_\n S_k .
$$
We now prove the claim by induction on $k$. Let $1\le k\le q-1$ and assume that $D_iF=0$ for $1\le i<k$. Applying \eqref{Leibniz rule} to $E_\n=F\cdot h(z)h(\n z)$ we get (the terms with $1\le i\le k-1$ vanish) 
$$
D_kE_\n=F\cdot D_k\big(h(z)h(\n z)\big)+D_kF\cdot h(z)h(\n z)=E_\n S_k+D_kF\cdot h(z)h(\n z),
$$
since $F\cdot h(z)h(\n z)\,S_k=E_\n S_k$. By comparing this with $D_kE_\n=E_\n S_k$, we get $D_kF\cdot h(z)h(\n z)=0$, therefore $D_kF=0$. This proves the claim.

 We now construct the function $G_\n$. Since $\psmat{1}{b}{0}{1}\in\Gamma_0(\n)$ for every $b\in A$, we have $F(z+b)=F(z)$ for all $b\in A$. {Since $(1+X)^{-|\n|}=(1+X^q)^{-|\n|/q}$, we have $\binom{-|\n|}{k}=0$ for $1\le k\le q-1$, hence $\mathcal{D}_k(u^{|\n|})=0$ for $1\le k\le q-1$ by Lemma \ref{hyperderivatives of powers of u}(b). Since $D_k=(-\tilde{\pi})^{-k}\mathcal{D}_k$ and $D_kF=0$ for $1\le k\le q-1$, by \eqref{Leibniz rule} we get
$$
\mathcal{D}_k(u^{|\n|}F)=\sum_{i+j=k}\mathcal{D}_i(u^{|\n|})\,\mathcal{D}_jF=u^{|\n|}\mathcal{D}_kF=0\qquad(1\le k\le q-1),
$$
since $\mathcal{D}_0$ is the identity and $\mathcal{D}_i(u^{|\n|})=0$ for $1\le i\le q-1$. The function $u^{|\n|}F$ is holomorphic on $\Omega$, it is invariant under the translations by $A$, and $u^{|\n|}F\in1+uA[[u]]$. Hence, by Lemma \ref{hyperderivatives of powers of u}(c), the $u$-expansion of $u^{|\n|}F$ belongs to $C[[u^q]]$, consequently the $u$-expansion of $F$ belongs to $C((u^q))$.} Clearly, the $u$-expansion of $E_\n^{\,q}$ also belongs to $C((u^q))$. Thus the $u$-expansion of the modular function
$$
\Psi:=\frac{E_\n^{\,q+1}}{h(z)h(\n z)}=E_\n^{\,q}\cdot F
$$
(of weight $0$, type $0$) belongs to $C((u^q))$. Note that $\Psi\in u^{q-|\n|}\big(1+uA[[u]]\big)$, since $E_\n\in u+u^2A[[u]]$. By Lemma \ref{q-th root of modular functions}, there exists a unique modular function $G_\n$ for $\Gamma_0(\n)$ such that $G_\n^{\,q}=\Psi$, and its $u$-expansion at $\infty$ is of the form $u^{1-|\n|/q}+\cdots$. Since $q\ord_\tau G_\n=\ord_\tau\Psi\ge0$ for every $\tau\in\Omega$, the function $G_\n$ is holomorphic on $\Omega$.

 By Proposition \ref{En is modular}(d), we have
\begin{align*}
\Psi(W_\n z)=\Psi\big|_{0,0}W_\n&=\frac{(E_\n|W_\n)^{q+1}}{(h|W_\n)\cdot(h(\n z)|W_\n)}\\
&=\frac{(-E_\n)^{q+1}}{\n^{(q+1)/2}h(\n z)\cdot\n^{-(q+1)/2}h(z)}=\Psi(z),
\end{align*}
since $q+1$ is even. Therefore $G_\n(W_\n z)^q=G_\n(z)^q$ i.e., $G_\n(W_\n z)=G_\n(z)$. Finally, let $\tau\in\Omega$. Since $h(z)h(\n z)$ is non-zero at $\tau$, we have $(q+1)\ord_\tau E_\n=\ord_\tau\Psi=q\ord_\tau G_\n$. Since $\gcd(q,q+1)=1$, we conclude that $q$ divides $\ord_\tau E_\n$. This completes the proof.
\end{proof}

\section{Drinfeld modular forms for $\Gamma_0(\n)$ with $\deg\n=2$}\label{degree two section}

Throughout this section, $\n=T^2+\nu_1T+\nu_0\in A$ denotes a monic polynomial of degree $2$. For such $\n$, the curve $X_0(\n)$ has genus $0$ (cf. \cite[\S1]{Sch97}). We follow the notations of \S\ref{Introduction} (i.e., $\n'$, $\alpha$, $\n_1$, $\n_2$ and Cases (I), (II), (III)).

\subsection{Cusps and elliptic points}\label{subsection cusps and elliptic points}
We start by describing the cusps of $\Gamma_0(\n)$.

\begin{lem}\label{cusps of Gamma0(n)}
The cusps of $\Gamma_0(\n)$ are represented by $\infty$, $0$ in Case (I), by $\infty$, $0$, $1/\n_1$, $1/\n_2$ in Case (II), and by $\infty$, $0$, $m:=1/\n_1$ in Case (III). In Case (III), the stabilizer of $\infty$ in $\gamma_m^{-1}\Gamma_0(\n)\gamma_m$ consists of the matrices $\psmat{\lambda}{\beta}{0}{\lambda}$ with $\lambda\in\F_q^\times$ and $\beta\in A$, where $\gamma_m:=\psmat{1}{0}{\n_1}{1}$.
\end{lem}

\begin{proof}
By \cite[Proposition 1]{Sch97}, every cusp of $\Gamma_0(\n)$ is represented by $x/y$ with $x,y\in A_+$, $y\mid\n$ and $(x,\n)=1$, and $x/y$, $x'/y'$ represent the same cusp if and only if $y=y'$ and $x\equiv\mu x'$ modulo $(y,\n/y)$ for some $\mu\in\F_q^\times$. Since $\deg\n=2$, we have $(y,\n/y)=1$, except for $y=\n_1$ in Case (III), where $(y,\n/y)=\n_1$ and $A/(\n_1)=\F_q$. Hence every monic divisor $y$ of $\n$ gives exactly one cusp, which is represented by $1/y$. Here $1/1$ and $1/\n$ represent the cusps $0$ and $\infty$, respectively. The stabilizer of $\infty$ in $\GL_2(A)$ is the group $B(A)$ of upper triangular matrices in $\GL_2(A)$. Now suppose that we are in Case (III). A matrix $\gamma=\psmat{\lambda}{\beta}{0}{\delta}\in B(A)$ belongs to $\gamma_m^{-1}\Gamma_0(\n)\gamma_m$ if and only if the lower left entry $\n_1(\lambda-\delta)-\n_1^2\beta$ of $\gamma_m\gamma\gamma_m^{-1}$ is divisible by $\n_1^2$, i.e., if and only if $\lambda=\delta$. This proves the lemma.
\end{proof}

We now fix some matrices which move $\infty$ to the cusps. We set $\sigma_\infty:=1$ and $\sigma_0:=W_\n$, so that $\sigma_0(\infty)=W_\n(\infty)=0$. In Case (II), we set $\sigma_{1/\n_2}:=W_{\n_1}$ and $\sigma_{1/\n_1}:=W_{\n_2}$, where
$$
W_{\n_1}:=\pmat{\n_1a_1}{b_1}{\n c_1}{\n_1d_1}\quad\text{with }a_1,b_1,c_1,d_1\in A\ \text{ such that }\ \n_1a_1d_1-\n_2b_1c_1=1,
$$
so that $\det W_{\n_1}=\n_1$, and $W_{\n_2}$ is defined similarly. By \cite[Lemma 8]{Sch97}, the matrix $W_{\n_1}$ (resp., $W_{\n_2}$) maps the cusp $\infty$ to the cusp $1/\n_2$ (resp., $1/\n_1$). In Case (III), we set $\sigma_m:=\gamma_m$, so that $\sigma_m(\infty)=1/\n_1=m$. The matrices $W_\n$, $W_{\n_1}$ and $W_{\n_2}$ normalize $\Gamma_0(\n)$ and induce involutions on $X_0(\n)$, they are known as Atkin-Lehner involutions. We call the cusps other than $m$ the regular cusps.

Let $f\ne0$ be a meromorphic Drinfeld modular form for $\Gamma_0(\n)$ and let $x$ be a cusp. The function $f|\sigma_x$ has a $u$-expansion at $\infty$. We define the order of vanishing of $f$ at the cusp $x$ by $\ord_xf:=\ord_\infty(f|\sigma_x)$ (cf. \cite[(2.8.4)]{GR96}). For $x=\infty$, this is the order of vanishing defined in \S\ref{Preliminaries}, since $\sigma_\infty=1$. Note that $f$ is holomorphic at $x$ if and only if $\ord_xf\ge0$.

We now compare the orders of vanishing with the valuations $v_P$ on $X_0(\n)$ (cf. \S\ref{Preliminaries}). Let $\phi\ne0$ be a modular function for $\Gamma_0(\n)$, and let $P$ be a point of $X_0(\n)$. If $P$ is a cusp $x$ (resp., the image of $\tau\in\Omega$), we write $\ord_P\phi:=\ord_x\phi$ (resp., $\ord_P\phi:=\ord_\tau\phi$). Then $v_P(\phi)\ge0$ (resp., $v_P(\phi)>0$) if and only if $\ord_P\phi\ge0$ (resp., $\ord_P\phi>0$) (cf. \cite[(2.7.6), (2.7.7), (2.10)]{GR96}). In particular, $v_P(\phi)=0$ if and only if $\ord_P\phi=0$. Moreover, the function $u^{q-1}$ is a local parameter of $X_0(\n)$ at $\infty$, as for $\GL_2(A)$ (cf. \cite[(5.6), (5.14)]{Gek88}, \cite[(2.7.3)]{GR96}), hence $v_\infty(\phi)=\ord_\infty\phi/(q-1)$. Note that $\ord_P\phi$ and $v_P(\phi)$ have the same sign. More precisely, $\ord_P\phi=c_P\,v_P(\phi)$ for some integer $c_P\ge1$ depending only on $P$.
Finally, if $\phi$ is holomorphic on $\Omega$ and at all cusps, i.e., $\ord_P\phi\ge0$ for all points $P$ of $X_0(\n)$, then $\phi$ is a constant.

{Next, we discuss the elliptic points of $\Gamma_0(\n)$. Let $\tau\in\Omega$. For $\gamma=\psmat{a}{b}{c}{d}\in\mathrm{Stab}_{\GL_2(A)}(\tau)$, we define $\lambda_\gamma:=c\tau+d$, so that $\gamma\,(\tau,1)^t=\lambda_\gamma\,(\tau,1)^t$. Since $\tau\notin K_\infty$, the map $\gamma\mapsto\lambda_\gamma$ is an injective homomorphism from $\mathrm{Stab}_{\GL_2(A)}(\tau)$ to $C^\times$. Its image is either $\F_q^\times$ (i.e., $\mathrm{Stab}_{\GL_2(A)}(\tau)$ is the center $Z$) or $\F_{q^2}^\times$, and the latter happens if and only if $\tau$ is $\GL_2(A)$-equivalent to an element of $\F_{q^2}\setminus\F_q$, i.e., if and only if $j(\tau)=0$ (cf. \cite[Page 681 and (5.15)]{Gek88}, \cite[\S1]{MS15}).

Let $e_\tau$ be the order of $\mathrm{Stab}_{\Gamma_0(\n)}(\tau)/Z$. Then $e_\tau\in\{1,q+1\}$, and $\tau$ is called an elliptic point of $\Gamma_0(\n)$ if $e_\tau=q+1$. Moreover, $\Gamma_0(\n)$ has elliptic points if and only if every monic irreducible divisor of $\n$ has even degree, and in this case there are exactly $2^s$ elliptic points modulo $\Gamma_0(\n)$, where $s$ is the number of monic irreducible divisors of $\n$ (cf. \cite[V.4, VII.5]{Gek86a}, \cite[\S3]{BBN15}). In particular, there are exactly two elliptic points modulo $\Gamma_0(\n)$ in Case (I), and none in Cases (II) and (III).}

\begin{lem}\label{local behaviour at cusps and elliptic points}
Let $f\ne0$ be a meromorphic Drinfeld modular form of weight $k$, type $l$ for $\Gamma_0(\n)$.
\begin{enumerate}
\item[(a)] For a regular cusp $x$, the $u$-expansion of $f|\sigma_x$ only contains the powers $u^i$ with $i\equiv l\pmod{q-1}$.
\item[(b)] Let $\tau\in\Omega$ be an elliptic point and $\gamma\in\mathrm{Stab}_{\Gamma_0(\n)}(\tau)$. Then $\lambda_\gamma^{(q-1)\ord_\tau f+(q+1)l-k}=1$, and $(q-1)\ord_\tau f\equiv k-(q+1)l\pmod{q^2-1}$. In particular, every Drinfeld modular form of weight $2$, type $1$ for $\Gamma_0(\n)$ vanishes at every elliptic point.
\end{enumerate}
\end{lem}

\begin{proof}
(a) This follows from the fact that the Atkin-Lehner involutions preserve the space.

(b) If $\lambda_\gamma\in\F_q$, then $\gamma=\lambda_\gamma\cdot1$, since the matrix $\gamma-\lambda_\gamma$ has entries in $A$ and annihilates $(\tau,1)$. Otherwise, the characteristic polynomial of $\gamma$, whose coefficients belong to $A\cap\F_{q^2}=\F_q$, has the roots $\lambda_\gamma$ and $\lambda_\gamma^q$. In both cases, we have $\det\gamma=\lambda_\gamma^{q+1}$, and the derivative of $z\mapsto\gamma z$ at $\tau$ is $\det\gamma/\lambda_\gamma^2=\lambda_\gamma^{q-1}$. By comparing the leading terms at $\tau$ of both sides of $f(\gamma z)=(\det\gamma)^{-l}(cz+d)^kf(z)$, we get $\lambda_\gamma^{(q-1)\ord_\tau f}=\lambda_\gamma^{k-(q+1)l}$. Since $e_\tau=q+1$, the group $\mathrm{Stab}_{\Gamma_0(\n)}(\tau)$ has order $q^2-1$, and $\lambda_\gamma$ runs through $\F_{q^2}^\times$, which gives the congruence. For $(k,l)=(2,1)$, the relation becomes $\lambda_\gamma^{(q-1)(\ord_\tau f+1)}=1$. By choosing $\gamma$ with $\lambda_\gamma\notin\F_q$, we get $\ord_\tau f\ge1$.
\end{proof}

\subsection{Orders of vanishing at the cusps}
We now compute the orders of vanishing of the functions $E_\n$, $h$ and $h(\n z)$ at the cusps.

\begin{lem}\label{orders of En h and h(nz)}
\begin{enumerate}
\item[(a)] In Case (II), we have
\begin{gather*}
E_\n|W_{\n_1}=\n_1E(\n_1z)-\n_2E(\n_2z),\\
h|W_{\n_1}=\n_1^{(q+1)/2}h(\n_1z),\qquad h(\n z)|W_{\n_1}=\n_1^{-(q+1)/2}h(\n_2z),
\end{gather*}
and similar formulas hold for $W_{\n_2}$. In Case (III), we have
$$
E_\n|\gamma_m=E(z)-E(z+1/\n_1),\qquad h|\gamma_m=h,\qquad h(\n z)|\gamma_m=\n_1^{-q-1}h(z+1/\n_1).
$$
\item[(b)] {The orders of vanishing} of the triple $(E_\n,h,h(\n z))$ at the cusps are given as follows: $(1,1,q^2)$ at $\infty$, $(1,q^2,1)$ at $0$, $(q,q,q)$ at $1/\n_1$ and at $1/\n_2$ in Case (II), and $(2,1,1)$ at $m$ in Case (III).
\end{enumerate}
\end{lem}

\begin{proof}
(a) Let $(c,d)$ be the bottom row of $W_{\n_1}$ (resp., $\gamma_m$). We have the factorizations
\begin{gather*}
W_{\n_1}=\pmat{a_1}{b_1}{\n_2c_1}{\n_1d_1}\pmat{\n_1}{0}{0}{1},\qquad
\pmat{\n}{0}{0}{1}W_{\n_1}=\pmat{\n_1a_1}{\n_2b_1}{c_1}{d_1}\pmat{\n}{0}{0}{\n_1},\\
\pmat{\n}{0}{0}{1}\gamma_m=\pmat{\n_1}{-1}{1}{0}\pmat{\n_1}{1}{0}{\n_1},
\end{gather*}
where the first factors on the right hand sides belong to $\SL_2(A)$. Since $h(\gamma z)=(cz+d)^{q+1}h(z)$ for $\gamma\in\SL_2(A)$, these factorizations give
\begin{gather*}
h(W_{\n_1}z)=(cz+d)^{q+1}h(\n_1z),\qquad h(\n W_{\n_1}z)=\n_1^{-q-1}(cz+d)^{q+1}h(\n_2z),\\
h(\n\gamma_mz)=\n_1^{-q-1}(cz+d)^{q+1}h(z+1/\n_1).
\end{gather*}
Since $\det W_{\n_1}=\n_1\in A_+$ and $\gamma_m\in\SL_2(A)$, the formulas for $h$ and $h(\n z)$ follow from the definition of the slash operator. In particular, we get
$$
H(W_{\n_1}z)=\n_1^{q+1}\frac{h(\n_1z)}{h(\n_2z)}\quad\text{and}\quad H(\gamma_mz)=\n_1^{q+1}\frac{h(z)}{h(z+1/\n_1)}.
$$
By applying $\Theta$ to these equalities and using \eqref{Theta E and Theta h}, \eqref{chain rule for Theta} and \eqref{Theta of H(gamma z)}, we get the formulas for $E_\n|W_{\n_1}$ and $E_\n|\gamma_m$.

(b) By \eqref{u-expansion of E(az)} and \eqref{u-expansion of h(az)}, for every $a\in A_+$, {we have $\ord_\infty E(az)=\ord_\infty h(az)=|a|$, and the leading coefficients of $E(az)$ and $h(az)$} are $1$ and $-1$, respectively.

We first consider the cusps $\infty$ and $0$. By Proposition \ref{En is modular}(c), we have $E_\n\in u+u^2A[[u]]$, hence {$\ord_\infty E_\n=1$}. By \eqref{u-expansion of h(az)} with $a=1$ and $a=\n$, {we have $\ord_\infty h=1$ and $\ord_\infty h(\n z)=|\n|=q^2$}. Since $\sigma_0=W_\n$, by Proposition \ref{En is modular}(d) we have $E_\n|W_\n=-E_\n$, $h|W_\n=\n^{(q+1)/2}h(\n z)$ and $h(\n z)|W_\n=\n^{-(q+1)/2}h(z)$. Hence the orders {of vanishing} of $E_\n$, $h$ and $h(\n z)$ at $0$ are $1$, $q^2$ and $1$, respectively.

Next, we consider Case (II). For the cusp $1/\n_2$, we have $\sigma_{1/\n_2}=W_{\n_1}$. By (a), the functions $h|W_{\n_1}$ and $h(\n z)|W_{\n_1}$ are non-zero constant multiples of $h(\n_1z)$ and $h(\n_2z)$, respectively. Since $|\n_1|=|\n_2|=q$, by \eqref{u-expansion of h(az)} {both of them have order of vanishing $q$ at $\infty$}. Moreover, by (a) and \eqref{u-expansion of E(az)}, we have
$$
E_\n|W_{\n_1}=\n_1E(\n_1z)-\n_2E(\n_2z)=(\n_1-\n_2)\,u^q+\mathcal{O}(u^{q+1}),
$$
where $\n_1-\n_2=c_2-c_1\ne0$. Thus {$\ord_\infty(E_\n|W_{\n_1})=q$}. By interchanging the roles of $\n_1$ and $\n_2$ (i.e., by using $W_{\n_2}$), we get the same orders {of vanishing} at the cusp $1/\n_1$.

Finally, we consider Case (III), where $\sigma_m=\gamma_m$. By (a), we have $h|\gamma_m=h$, {hence $\ord_mh=\ord_\infty h=1$}. Let $\eta:=e_L(\tilde{\pi}/\n_1)$. Since $\tilde{\pi}/\n_1\notin L$, we have $\eta\ne0$. Since $e_L$ is additive, we have $1/u(z+1/\n_1)=e_L(\tilde{\pi}z)+e_L(\tilde{\pi}/\n_1)=1/u+\eta$, and hence
$$
u(z+1/\n_1)=\frac{u}{1+\eta u}=u-\eta u^2+\mathcal{O}(u^3).
$$
Similarly, for $a\in A_+$ with $\deg a\ge1$, we have $1/u(az+a/\n_1)=1/u_a+e_L(\tilde{\pi}a/\n_1)$, and
$$
u(az+a/\n_1)=\frac{u_a}{1+e_L(\tilde{\pi}a/\n_1)\,u_a}=\mathcal{O}(u^{|a|}).
$$
Since $E(z)=\sum_{a\in A_+}a\,u(az)$ and $q\ge3$, we get
$$
E(z+1/\n_1)=\sum_{a\in A_+}a\,u(az+a/\n_1)=u-\eta u^2+\mathcal{O}(u^3).
$$
Since $E=u+\mathcal{O}(u^q)$ (cf. Example \ref{construction of E}), by (a) we obtain
$$
E_\n|\gamma_m=E(z)-E(z+1/\n_1)=\eta u^2+\mathcal{O}(u^3),
$$
{hence $\ord_mE_\n=\ord_\infty(E_\n|\gamma_m)=2$}. Since $h=-u+\mathcal{O}(u^q)$ (cf. Example \ref{Poincare series h}), we also have $h(z+1/\n_1)=-u(z+1/\n_1)+\mathcal{O}(u^q)=-u+\mathcal{O}(u^2)$. Thus, by (a), {we have $\ord_mh(\n z)=\ord_\infty\big(\n_1^{-q-1}h(z+1/\n_1)\big)=1$}. This proves (b).
\end{proof}

\subsection{The function $j_\n$}
In this subsection, we construct the function $j_\n$ and prove the properties of $j_\n$ stated in \S\ref{Introduction}.

\begin{prop}\label{function jn}
The divisor of the function $H:=h(z)/h(\n z)$ on $X_0(\n)$ is $(q+1)([0]-[\infty])$. There exists a unique function $j_\n$ such that $j_\n^{\,q+1}=H$ and the $u$-expansion of $j_\n$ at $\infty$ is of the form $u^{1-q}+\cdots$. Moreover, $j_\n$ is a modular function for $\Gamma_0(\n)$ with divisor $[0]-[\infty]$, and $j_\n\in u^{1-q}\big(1+u^{q-1}A[[u^{q-1}]]\big)$.
\end{prop}

\begin{proof}
Since $H$ has no zeros or poles on $\Omega$ (cf. Proposition \ref{En is modular}), {the divisor of $H$ is supported on the cusps. By Lemma \ref{orders of En h and h(nz)}(b), we have $\ord_xH=0$ at every cusp $x\ne0,\infty$, i.e., $v_x(H)=0$ for such $x$ (cf. \S\ref{subsection cusps and elliptic points}). Moreover, $\ord_\infty H=1-q^2$, hence $v_\infty(H)=-(q+1)$. Since the divisor of $H$ has degree $0$, it follows that} the divisor of $H$ is $(q+1)([0]-[\infty])$. Recall that $H\in u^{1-q^2}\big(1+u^{q-1}A[[u^{q-1}]]\big)$, since $|\n|=q^2$. In particular, the leading coefficient of the $u$-expansion of $H$ is $1$.

 {Since $X_0(\n)$ has genus $0$, there exists a modular function $t$ for $\Gamma_0(\n)$ with divisor $[0]-[\infty]$.} {Since $v_\infty(t)=-1$ and $v_\infty(t)=\ord_\infty t/(q-1)$ (cf. \S\ref{subsection cusps and elliptic points}), we have $\ord_\infty t=1-q$, i.e.,} the $u$-expansion of $t$ is of the form $c\,u^{1-q}+\cdots$ with $c\in C^\times$. Let $j_\n:=t/c$. Then $j_\n$ is a modular function for $\Gamma_0(\n)$ with divisor $[0]-[\infty]$, and its $u$-expansion is of the form $u^{1-q}+\cdots$. 
{Since $j_\n$ has exactly one pole on $X_0(\n)$, which is simple, we have $[C(X_0(\n)):C(j_\n)]=1$, i.e., $C(X_0(\n))=C(j_\n)$.} The functions $H$ and $j_\n^{\,q+1}$ have the same divisor $(q+1)([0]-[\infty])$, hence $H/j_\n^{\,q+1}$ has no zeros or poles on $X_0(\n)$. Consequently, $H/j_\n^{\,q+1}$ is  a constant. By comparing the leading coefficients of the $u$-expansions, we get $j_\n^{\,q+1}=H$. Clearly, $j_\n$ is unique satisfying this relation.

Finally, we show that $j_\n\in u^{1-q}\big(1+u^{q-1}A[[u^{q-1}]]\big)$. Since $j_\n$ is a modular function for $\Gamma_0(\n)$, its $u$-expansion belongs to $C((u^{q-1}))$, so we can write $j_\n=u^{1-q}(1+s)$ with $s=\sum_{n\ge1}s_nu^{n(q-1)}\in u^{q-1}C[[u^{q-1}]]$. Comparing the $u$-expansions of $j_\n$ and $H$, we have $(1+s)^{q+1}=u^{q^2-1}H=1+\sum_{n\ge1}r_nu^{n(q-1)}$ with $r_n\in A$. For $n\ge1$, the coefficient of $u^{n(q-1)}$ in $(1+s)^{q+1}$ is equal to $(q+1)s_n+P_n(s_1,\dots,s_{n-1})$ for some polynomial $P_n$ with integer coefficients. Since $q+1\equiv1\pmod p$, we get $s_n=r_n-P_n(s_1,\dots,s_{n-1})$, and by induction on $n$, we have $s_n\in A$ for all $n\ge1$. This proves the proposition.
\end{proof}


\begin{remark}\label{remark on Gekeler}
Note that $j_\n^{\,q^2-1}=\Delta(z)/\Delta(\n z)$, where $\Delta=-h^{q-1}$ is the discriminant function. When $\n$ is irreducible, Gekeler showed that $\Delta(z)/\Delta(\n z)$ is a constant multiple of $(\Delta/F_\n)^{q^2-1}$, where $F_\n$ is an explicit product of Eisenstein series of weight $1$ for the principal congruence subgroup $\Gamma(\n)$ (cf. \cite[\S4]{Gek86b}). Thus, in this case, $j_\n$ is a constant multiple of $\Delta/F_\n$. By \cite[Corollary 3.18]{Gek97}, $(q-1)(q^2-1)$ is the largest integer $r'$ for which $\Delta(z)/\Delta(\n z)$ has an $r'$-th root in the group of nowhere vanishing holomorphic functions on $\Omega$, and $j_\n$ is a constant multiple of the $(q-1)$-th power of such a root. For an irreducible polynomial $\n=P$, the equality $C(X_0(P))=C(j_P)$ was shown in \cite{FHP25}.
\end{remark}

\subsection{Some $u$-expansions at $\infty$}
We recall the following $u$-expansions.

\begin{lem}\label{u-expansions at infty}
\begin{enumerate}
\item[(a)] We have
$$
h(\n z)=-\frac{u^{q^2}}{f_\n(u)}\big(1+\mathcal{O}(u^{q^2(q-1)})\big)\quad\text{and}\quad E(\n z)=\frac{u^{q^2}}{f_\n(u)}\big(1+\mathcal{O}(u^{q^2(q-1)})\big),
$$
where $f_\n(u)=1+\ell_1(\n)u^{q(q-1)}+\n u^{q^2-1}$ (cf. \eqref{Carlitz module of n}).
\item[(b)] We have $j_\n=u^{1-q}+u^{(q-1)(q-2)}+\mathcal{O}(u^{(q-1)^2})$.
\item[(c)] We have
$$
\frac{E_\n^{\,q+1}}{h(z)\,h(\n z)}=u^{-q(q-1)}\Big[\big(1+u^{(q-1)^2}\big)\big(1+\n'u^{q-1}+\n u^{2(q-1)}\big)\Big]^q\big(1+\mathcal{O}(u^{(2q+1)(q-1)})\big).
$$
\end{enumerate}
\end{lem}

\begin{proof}
{(a) This follows by replacing $z$ by $\n z$ in $h\in-u\big(1+u^{q-1}A[[u^{q-1}]]\big)$ and $E\in u\big(1+u^{q-1}A[[u^{q-1}]]\big)$ (cf. Examples \ref{Poincare series h} and \ref{construction of E}), since $u(\n z)=u^{q^2}/f_\n(u)$ and $u(\n z)^{q-1}=\mathcal{O}(u^{q^2(q-1)})$. (b) follows by comparing the $u$-expansions of $j_\n^{\,q+1}$ and $H=h(z)/h(\n z)$, using (a) and \eqref{precise u-expansion of h}.}

(c) By \eqref{precise u-expansion of h}, \eqref{precise u-expansion of E} and (a), we have
\begin{align*}
\frac{E_\n}{h(z)h(\n z)}&=\frac Eh\cdot\frac1{h(\n z)}-\n\,\frac{E(\n z)}{h(\n z)}\cdot\frac1h\\
&=u^{-q^2}\Big(\big(1+[1]u^{q(q-1)}\big)f_\n(u)-\n u^{q^2-1}\big(1-u^{(q-1)^2}\big)+\mathcal{O}(u^{(2q+1)(q-1)})\Big)\\
&=u^{-q^2}\Big(1+\n'^{\,q}u^{q(q-1)}+\n^qu^{2q(q-1)}+\mathcal{O}(u^{(2q+1)(q-1)})\Big),
\end{align*}
where the last equality follows from $\ell_1(\n)+[1]=\n'^{\,q}$ and $[1]\ell_1(\n)+\n=\n^q$ (cf. \eqref{Carlitz module of n}). Note that $1+\n'^{\,q}u^{q(q-1)}+\n^qu^{2q(q-1)}=\big(1+\n'u^{q-1}+\n u^{2(q-1)}\big)^q$. Moreover, by \eqref{precise u-expansion of E}, we have $E_\n=u\big(1+u^{(q-1)^2}\big)\big(1+\mathcal{O}(u^{q(q-1)})\big)$ (note that $\n E(\n z)=\mathcal{O}(u^{q^2})$). Now (c) follows from $E_\n^{\,q+1}/(h(z)h(\n z))=E_\n^{\,q}\cdot E_\n/(h(z)h(\n z))$.
\end{proof}

\subsection{\texorpdfstring{{The zeros of $E_\n$}}{The zeros of E_n}}
We have now all the information that is required to compute the modular function $G_\n$ of Theorem \ref{q-th power theorem in text} explicitly.

\begin{thm}\label{divisor of En theorem}
Let $\n\in A$ be a monic polynomial of degree $2$.
\begin{enumerate}
\item[(i)] We have $G_\n=j_\n+\n'+\n/j_\n$, i.e.,
\begin{equation}\label{equation with E_n and j_n}
E_\n^{\,q+1}=h(\n z)^2\,j_\n\,\big(j_\n^{\,2}+\n'j_\n+\n\big)^q.
\end{equation}
In particular, the $u$-expansion of $G_\n$ at $\infty$ belongs to $u^{1-q}A[[u^{q-1}]]$.
\item[(ii)] We have $j_\n(W_\n z)=\n/j_\n(z)$.
\item[(iii)] In Case (I), the function $j_\n$ takes the values $\alpha-T$ and $\alpha^q-T$ at the two orbits of elliptic points of $\Gamma_0(\n)$ in $\Omega$ (cf. \S\ref{subsection cusps and elliptic points}), and {$\ord_\tau E_\n=q$ for every elliptic point $\tau$}. Furthermore, $E_\n$ is non-zero on the rest of $\Omega$. In Case (II) (resp., Case (III)), $E_\n$ is non-zero on $\Omega$, and {$\ord_{1/\n_1}E_\n=\ord_{1/\n_2}E_\n=q$ (resp., $\ord_mE_\n=2$)}.
\end{enumerate}
\end{thm}

Note that, if we write $\n=(T-r_1)(T-r_2)$ with $r_1,r_2\in\F_{q^2}$, then $\n'=2T-r_1-r_2$, and $j_\n^{\,2}+\n'j_\n+\n=(j_\n+T-r_1)(j_\n+T-r_2)$. In particular, in Case (I) (resp., Case (II), Case (III)), the polynomial $j_\n^{\,2}+\n'j_\n+\n$ factors as $(j_\n+T-\alpha)(j_\n+T-\alpha^q)$ (resp., $(j_\n+\n_1)(j_\n+\n_2)$, $(j_\n+\n_1)^2$).

\begin{proof}[Proof of Theorem \ref{divisor of En theorem}]
(i) By Theorem \ref{q-th power theorem in text} and Lemma \ref{orders of En h and h(nz)}, the function $G_\n^{\,q}=\frac{E_\n^{\,q+1}}{(h(z)h(\n z))}$ has no poles on $\Omega$, and its {order of vanishing} is $-q(q-1)$ at $\infty$ and at $0$, $q(q-1)$ at $1/\n_1$ and $1/\n_2$ in Case (II), and $2q$ at $m$ in Case (III). {Hence the order of vanishing of $G_\n$ is $1-q$ at $\infty$ and at $0$, $q-1$ at $1/\n_1$ and $1/\n_2$ in Case (II), and $2$ at $m$ in Case (III). By Lemma \ref{orders of En h and h(nz)}(b) the function $j_\n$ (recall that $j_\n^{\,q+1}=H$) has no zeros or poles on $\Omega$ with order of vanishing $1-q$ at $\infty$, $q-1$ at $0$, and $0$ at the other cusps. Thus the modular function $\phi:=j_\n G_\n$ is holomorphic on $\Omega$ and at every cusp other than $\infty$ (note that $\ord_0\phi=(q-1)+(1-q)=0$), and $\ord_\infty\phi=2(1-q)$. Since the $u$-expansions of $\phi$ and $j_\n$ belong to $C((u^{q-1}))$ and $j_\n=u^{1-q}+\cdots$, there exist $\mu_1,\mu_0\in C$ such that $\ord_\infty(\phi-\mu_1j_\n^{\,2}-\mu_0j_\n)\ge0$. Then $\phi-\mu_1j_\n^{\,2}-\mu_0j_\n$ is holomorphic on $\Omega$ and at all cusps, consequently it is a constant $\mu_{-1}\in C$. Therefore $G_\n=\mu_1j_\n+\mu_0+\mu_{-1}j_\n^{-1}$}, i.e.,  $G_\n^{\,q}=\mu_1^qj_\n^{\,q}+\mu_0^q+\mu_{-1}^qj_\n^{-q}$. By Lemma \ref{u-expansions at infty}(b), we have $u^{q(q-1)}j_\n^{\,q}=1+u^{q(q-1)^2}+\mathcal{O}(u^{q^2(q-1)})$ and $u^{q(q-1)}j_\n^{-q}=u^{2q(q-1)}+\mathcal{O}(u^{q(q-1)(q+1)})$. Since $G_\n^{\,q}=E_\n^{\,q+1}/(h(z)h(\n z))$, multiplying the $u$-expansions of both sides by $u^{q(q-1)}$ and using Lemma \ref{u-expansions at infty}(c), we get
\begin{align*}
&\mu_1^q\big(1+u^{q(q-1)^2}\big)+\mu_0^qu^{q(q-1)}+\mu_{-1}^qu^{2q(q-1)}\\
&\qquad=\big(1+u^{q(q-1)^2}\big)\big(1+\n'^{\,q}u^{q(q-1)}+\n^qu^{2q(q-1)}\big)+\mathcal{O}(u^{(2q+1)(q-1)}).
\end{align*}
By comparing the constant terms, we get $\mu_1^q=1$. Since $q^2(q-1)\ge(2q+1)(q-1)$, this gives $\mu_0^qu^{q(q-1)}+\mu_{-1}^qu^{2q(q-1)}=\n'^{\,q}u^{q(q-1)}+\n^qu^{2q(q-1)}+\mathcal{O}(u^{(2q+1)(q-1)})$, i.e., $\mu_0^q=\n'^{\,q}$ and $\mu_{-1}^q=\n^q$. Since the map $x\mapsto x^q$ is injective on $C$, we get $\mu_1=1$, $\mu_0=\n'$ and $\mu_{-1}=\n$, i.e.,
\begin{equation}\label{explicit formula for Gn}
G_\n=j_\n+\n'+\frac{\n}{j_\n}=\frac{j_\n^{\,2}+\n'j_\n+\n}{j_\n}.
\end{equation}
Since $h(z)=h(\n z)j_\n^{\,q+1}$, we obtain $E_\n^{\,q+1}=h(\n z)^2j_\n(j_\n^{\,2}+\n'j_\n+\n)^q$. The last assertion of (i) follows from \eqref{explicit formula for Gn} and Proposition \ref{function jn}.

{(ii) Let $j'(z):=j_\n(W_\n z)$. By Theorem \ref{q-th power theorem in text} and \eqref{explicit formula for Gn}, we have $j'+\n/j'=j_\n+\n/j_\n$, i.e., $(j'-j_\n)(1-\n/(j_\n j'))=0$. Since $W_\n$ interchanges the cusps $\infty$ and $0$, the function $j'$ has a pole at $0$, whereas $j_\n$ vanishes at $0$. Thus $j'\ne j_\n$, and hence $j_\n j'=\n$.}

(iii) Since $h(\n z)$ and $j_\n$ have no zeros on $\Omega$, by (i) the zeros of $E_\n$ in $\Omega$ are exactly the zeros of $j_\n^{\,2}+\n'j_\n+\n$ in $\Omega$. Since $\mathrm{div}(j_\n)=[0]-[\infty]$ (cf. Proposition \ref{function jn}), the mapping $j_\n:X_0(\n)\to\mathbb{P}^1(C)$ is bijective. In particular, for every $c\in C$, the function $j_\n-c$ vanishes at exactly one point of $X_0(\n)$.

Suppose that we are in Case (II) (resp., Case (III)). By \eqref{explicit formula for Gn}, we have $j_\n^{\,2}+\n'j_\n+\n=j_\n\,G_\n$, and from the proof of part (i), its order of vanishing is $q-1$ at $1/\n_1$ and at $1/\n_2$ (resp., $2$ at $m$). Thus, in Case (II), the function $j_\n^{\,2}+\n'j_\n+\n=(j_\n+\n_1)(j_\n+\n_2)$ vanishes at the two cusps $1/\n_1$ and $1/\n_2$. Since each of $j_\n+\n_1$ and $j_\n+\n_2$ vanishes at exactly one point of $X_0(\n)$, the cusps $1/\n_1, 1/\n_2$ are the only zeros of $j_\n^{\,2}+\n'j_\n+\n$ on $X_0(\n)$. Similarly, in Case (III), we have $j_\n^{\,2}+\n'j_\n+\n=(j_\n+\n_1)^2$, and $\ord_m(j_\n+\n_1)=1$. Thus $j_\n+\n_1$ vanishes at $m$, and it is the only zero on $X_0(\n)$. Hence, in both Case(II) and (III), $j_\n^{\,2}+\n'j_\n+\n$ has no zeros in $\Omega$, i.e., $E_\n$ has no zeros on $\Omega$. The orders of vanishing of $E_\n$ at the cusps are given by Lemma \ref{orders of En h and h(nz)}.

Now suppose that we are in Case (I). Then $j_\n^{\,2}+\n'j_\n+\n=(j_\n-c_1)(j_\n-c_2)$, where $c_1:=\alpha-T$ and $c_2:=\alpha^q-T$ are distinct and non-zero. Since $j_\n$ has pole at the cusp $\infty$ and zero at the cusp $0$, the function $j_\n-c_i$ vanishes at exactly one point $P_i$ of $X_0(\n)$ with $P_i\in Y_0(\n)$ ($i=1,2$) and $P_1\ne P_2$. Hence the zeros of $E_\n$ in $\Omega$ are exactly the points lying above $P_1$ and $P_2$. Let $\tau_i\in\Omega$ be a point lying over $P_i$. For simplicity of notation, we write $a_i:=\ord_{\tau_i}E_\n$ and $b_i:=\ord_{\tau_i}(j_\n-c_i)\ge1$. Since $h(\n z)$, $j_\n$ and $j_\n-c_{i'}$ are non-zero at $\tau_i$, where $i'\in\{1,2\}$ with $i'\ne i$, from \eqref{equation with E_n and j_n} we get $(q+1)a_i=qb_i$. Since $\gcd(q,q+1)=1$, we have $a_i=qd_i$ for some integer $d_i\ge1$ with $b_i=(q+1)d_i$. On the other hand, by Proposition \ref{En is modular}(b), we have $(q+1)j_\n^{\,q}\,\Theta j_\n=\Theta H=-E_\n H=-E_\n j_\n^{\,q+1}$, hence $\Theta(j_\n-c_i)=\Theta j_\n=-E_\n j_\n$ (note that $q+1=1$ in $C$). Since $j_\n(\tau_i)\ne0$, we get $\ord_{\tau_i}\Theta(j_\n-c_i)=a_i$. Recall that $\Theta=\tilde{\pi}^{-1}\frac{d}{dz}$. Write $j_\n-c_i=(z-\tau_i)^{b_i}g(z)$ near $\tau_i$, where $g$ is holomorphic and non-zero at $\tau_i$. Then $\Theta(j_\n-c_i)=\tilde{\pi}^{-1}(z-\tau_i)^{b_i-1}\big(b_i\,g(z)+(z-\tau_i)\,g'(z)\big)$. If $p\mid b_i$, then $b_i=0$ in $C$, so $\Theta(j_\n-c_i)=\tilde{\pi}^{-1}(z-\tau_i)^{b_i}g'(z)$, and hence $a_i=\ord_{\tau_i}\Theta(j_\n-c_i)\ge b_i$, i.e., $qd_i\ge(q+1)d_i$, which is impossible. Therefore $p\nmid b_i$, so $b_i\,g(\tau_i)\ne0$ and $a_i=\ord_{\tau_i}\Theta(j_\n-c_i)=b_i-1$, i.e., $qd_i=(q+1)d_i-1$. Consequently, we obtain $d_i=1$, $\ord_{\tau_i}E_\n=q$ and $\ord_{\tau_i}(j_\n^{\,2}+\n'j_\n+\n)=q+1$. {Recall that $E_\n$ vanishes at every elliptic point (cf. Lemma \ref{local behaviour at cusps and elliptic points}(b)), and there are exactly two elliptic points modulo $\Gamma_0(\n)$ (cf. \S\ref{subsection cusps and elliptic points}). Hence the elliptic points are exactly the points lying over $P_1$ and $P_2$.} The result follows.
\end{proof}

We end this section with an application of Theorem \ref{divisor of En theorem}. Let $\Gamma_0^1(\n):=\Gamma_0(\n)\cap\SL_2(A)$, and $X_0^1(\n)$ be the Drinfeld modular curve associated to $\Gamma_0^1(\n)$. In Case (I), Franklin, Ho and Papikian proposed that $X_0^1(\n)$ is the elliptic curve defined by $y^2=x(x^2+\n'x+\n)$ (cf. \cite[\S4.2]{FHP25}). The following corollary proves this over $C$.

\begin{cor}\label{model of X01}
Let $x:=j_\n$ and $y:=E_\n^{(q+1)/2}\big/\big(h(\n z)\,(x^2+\n'x+\n)^{(q-1)/2}\big)$. Then the function field of $X_0^1(\n)$ is $C(x,y)$, with
$$
y^2=x\big(x^2+\n'x+\n\big).
$$
In particular, in Cases (I) and (II), the curve $X_0^1(\n)$ is isomorphic over $C$ to the elliptic curve defined by this equation.
\end{cor}

\begin{proof}
Since $E_\n\in M_{2,1}(\Gamma_0(\n))$, $h(\n z)\in M_{q+1,1}(\Gamma_0(\n))$ and $x^2+\n'x+\n$ is a modular function for $\Gamma_0(\n)$, we have $y(\gamma z)=(\det\gamma)^{-(q-1)/2}y(z)$ for all $\gamma\in\Gamma_0(\n)$. In particular, $y$ is a modular function for $\Gamma_0^1(\n)$. {Let $\varepsilon\in\F_q^\times$ be a non-square. Since $\psmat{1}{0}{0}{\varepsilon}\in\Gamma_0(\n)$ and $\varepsilon^{(q-1)/2}=-1$, we get $y(z/\varepsilon)=-y(z)$, i.e., $y\notin C(X_0(\n))$.  
Recall that the function field of $X_0^1(\n)$ is a quadratic extension of $C(X_0(\n))$ (cf. \cite[Lemma 2.3]{FHP25}). Since $C(X_0(\n))=C(x)$ (cf. proof of Proposition \ref{function jn}), the function field of $X_0^1(\n)$ is $C(x,y)$. By Theorem \ref{divisor of En theorem}(i), we have
$$
y^2=\frac{E_\n^{\,q+1}}{h(\n z)^2\,(x^2+\n'x+\n)^{q-1}}=x\big(x^2+\n'x+\n\big).
$$
In Case (I) (resp., Case (II)), the polynomial $x(x^2+\n'x+\n)=x(x+T-\alpha)(x+T-\alpha^q)$ (resp., $x(x+\n_1)(x+\n_2)$) has three distinct roots, thus this equation defines an elliptic curve over $C$. Now the result follows from the fact that smooth projective curves with the same function field are isomorphic.}
\end{proof}

\section{An integral basis for $M_{k,l}(\Gamma_0(\n))$}\label{integral basis section}

In this section, we prove Theorem \ref{integral basis intro}. Throughout the section we assume that $\n$ is a monic polynomial of degree $2$, $k\ge0$ and $0\le l\le q-2$ such that $k\equiv2l\pmod{q-1}$. Define $r_{k,l}:=\frac{k-2l}{q-1}$. For simplicity of notation, we write $r$ instead of $r_{k,l}$. Note that $r\ge-1$. 
Consider the function
\begin{equation}\label{new function Q}
Q:=
\begin{cases}
j_\n^{\,2}+\n'j_\n+\n\ &\text{ in Cases (I) and (II)},\\ j_\n+\n_1\ &\text{ in Case (III)}.
\end{cases}
\end{equation}
By Proposition \ref{function jn}, we have
\begin{equation}\label{u-expansion of Q}
Q\in\begin{cases}u^{2(1-q)}\big(1+u^{q-1}A[[u^{q-1}]]\big), & \text{in Cases (I) and (II)},\\ u^{1-q}\big(1+u^{q-1}A[[u^{q-1}]]\big), & \text{in Case (III)}.\end{cases}
\end{equation}
In Case (I), let $e_1,e_2\in\Omega$ be elliptic points of $\Gamma_0(\n)$ with $j_\n(e_1)=\alpha-T$ and $j_\n(e_2)=\alpha^q-T$ (cf. Theorem \ref{divisor of En theorem}(iii)).
By Proposition \ref{function jn}, Theorem \ref{divisor of En theorem} and its proof, the function $Q$ has no poles on $\Omega$. 
In Case (I), the zeros of $Q$ in $\Omega$ are the points which are $\Gamma_0(\n)$-equivalent to $e_1$ or $e_2$, and $\ord_{e_1}Q=\ord_{e_2}Q=q+1$. In Cases (II) and (III), $Q$ has no zeros in $\Omega$. Moreover, the order of vanishing of $Q$ is $2(1-q)$ (resp., $1-q$) at $\infty$ in Cases (I) and (II) (resp., Case (III)), $q-1$ at $1/\n_1$ and $1/\n_2$ in Case (II), $1$ at $m$ in Case (III), and $0$ at $0$ (since $j_\n$ vanishes at $0$, and $\n\ne0$, $\n_1\ne0$) (cf. proof of Theorem \ref{divisor of En theorem}(iii)).

\begin{dfn}\label{definition of fkl}
 Consider the function
$$
f_{k,l}:=E_\n^{\,\kappa_1}\,h(\n z)^{\kappa_2}\,j_\n^{\,\kappa_3}\,Q^{-\delta},
$$
where
$$
(\kappa_1,\kappa_2,\kappa_3):=\begin{cases}\big(\tfrac k2,\ 0,\ -\tfrac r2\big),&\text{if $r$ is even},\\[3pt] \big(\tfrac{k-q-1}2,\ 1,\ \tfrac{1-r}2\big),&\text{if $r$ is odd},\end{cases}
$$
and the integer $\delta$ is defined as follows:
\begin{enumerate}
\item In Case (I), $\delta:=\big\lfloor\frac{qk}{2(q+1)}\big\rfloor$ (resp., $\delta:=\big\lfloor\frac{q(k-q-1)}{2(q+1)}\big\rfloor$), if $r$ is even (resp., odd).
\item In Case (II), $\delta:=l+\frac{qr}2$ (resp., $\delta:=l+\frac{q(r-1)}2$), if $r$ is even (resp., odd).
\item In Case (III), $\delta:=k$ (resp., $\delta:=k-q$), if $r$ is even (resp., odd).
\end{enumerate}
Moreover, in Case (I), let $c_{k,l}\in\{0,\dots,q\}$ be such that $c_{k,l}\equiv r-l\pmod{q+1}$.
\end{dfn}

Recall the integer $N_{k,l}$ from \eqref{definition of Nkl}. Since $(r-l)/(q+1)=(k-(q+1)l)/(q^2-1)$ and $c_{k,l}\equiv r-l\pmod{q+1}$, in Case (I) we have $N_{k,l}=k+2\lfloor(r-l)/(q+1)\rfloor=k+2(r-l-c_{k,l})/(q+1)$. In Case (II) (resp., Case (III)), we have $N_{k,l}=k+2r$ (resp., $N_{k,l}=k+r$).

\begin{lem}\label{properties of fkl}
The function $f_{k,l}$ is a meromorphic Drinfeld modular form of weight $k$, type $l$ for $\Gamma_0(\n)$, with $u$-expansion in $A((u))$ and leading coefficient $(-1)^r$. The function $f_{k,l}$ has no zeros or poles on $\Omega$, except at the elliptic points in Case (I), where its order of vanishing is $c_{k,l}$. Furthermore, 
\begin{equation}
\text{the order of vanishing of } f_{k,l}:=\begin{cases}
 l+(q-1)N_{k,l} \  \text{at } \infty,\\
  l \ \text{at } 0,\\
  l \ \text{at } 1/\n_1,1/\n_2 \ \text{(in Case (II))},\\
   0 \  \text{at } m \ \text{(in Case (III))}.
\end{cases}
\end{equation}
\end{lem}

\begin{proof}
The weight of $f_{k,l}$ is $2\kappa_1+(q+1)\kappa_2=k$, and the type of $f_{k,l}$ is $\kappa_1+\kappa_2\equiv l\pmod{q-1}$. By Lemma \ref{orders of En h and h(nz)}, Proposition \ref{function jn} and Theorem \ref{divisor of En theorem}, the orders {of vanishing} of the functions $(E_\n,h(\n z),j_\n,Q)$ are given as follows:
\begin{enumerate}
\item $(1,q^2,1-q,2(1-q))$ at $\infty$, with $1-q$ instead of $2(1-q)$ for $Q$ in Case (III);
\item $(1,1,q-1,0)$ at $0$;
\item $(q,q,0,q-1)$ at $1/\n_1$ and at $1/\n_2$ in Case (II);
\item $(2,1,0,1)$ at $m$ in Case (III);
\item $(q,0,0,q+1)$ at $e_1$ and at $e_2$ in Case (I).
\end{enumerate}
These four functions have no other zeros or poles on $\Omega$. Recall that $k=2l+(q-1)r$, and note that $\kappa_1=l+(q-1)r/2$ (resp., $\kappa_1=l-1+(q-1)(r-1)/2$) if $r$ is even (resp., odd). Using these, a straightforward calculation shows that the order of vanishing of $f_{k,l}$ is $\kappa_1+\kappa_2+(q-1)\kappa_3=l$ at $0$, $q(\kappa_1+\kappa_2)-(q-1)\delta=l$ at $1/\n_i$ in Case (II), and $2\kappa_1+\kappa_2-\delta=0$ at $m$ in Case (III). At $e_i$ in Case (I), the order of vanishing of $f_{k,l}$ is $q\kappa_1-(q+1)\delta\in \{0,\dots,q\}$ (since $\delta=\lfloor q\kappa_1/(q+1)\rfloor$).
 Since $q\equiv-1$ and $q-1\equiv-2\pmod{q+1}$, we get $q\kappa_1-(q+1)\delta\equiv-\kappa_1\equiv r-l\equiv c_{k,l}\pmod{q+1}$ and $c_{k,l}\in\{0,\dots,q\}$ we conclude that $c_{k,l}=q\kappa_1-(q+1)\delta$. Therefore the order of vanishing of $f_{k,l}$ at $e_i$ is $c_{k,l}$.

Next, we compute the order of vanishing of $f_{k,l}$ at $\infty$. Note that $2\kappa_1=k-(q+1)\kappa_2$ and $2\kappa_3=\kappa_2-r$. Hence, by the orders of vanishing at $\infty$ given above, in Cases (I) and (II) we have
\begin{align*}
\ord_\infty f_{k,l}&=\kappa_1+q^2\kappa_2+(1-q)\kappa_3+2(q-1)\delta\\
&=\frac{k+(q-1)r}2+q(q-1)\kappa_2+2(q-1)\delta=l+(q-1)(r+q\kappa_2+2\delta),
\end{align*}
and similarly, in Case (III) we have $\ord_\infty f_{k,l}=l+(q-1)(r+q\kappa_2+\delta)$. In Case (II) (resp., Case (III)), by Definition \ref{definition of fkl}, we have $q\kappa_2+2\delta=2l+qr$ (resp., $q\kappa_2+\delta=k$), i.e., $r+q\kappa_2+2\delta=k+2r$ (resp., $r+q\kappa_2+\delta=k+r$), which is equal to $N_{k,l}$. In Case (I), we have $(q+1)\delta=q\kappa_1-c_{k,l}$ (see above), and
\begin{align*}
(q+1)(r+q\kappa_2+2\delta)&=(q+1)r+q(q+1)\kappa_2+2q\kappa_1-2c_{k,l}\\
&=(q+1)r+qk-2c_{k,l}=(q+1)k+2(r-l-c_{k,l}),
\end{align*}
where the last equality follows from $k=2l+(q-1)r$. Thus $r+q\kappa_2+2\delta=N_{k,l}$. Hence, in all cases, $\ord_\infty f_{k,l}=l+(q-1)N_{k,l}$. Finally, the leading coefficients of $E_\n$, $j_\n$ and $Q$ (resp., $h(\n z)$) are equal to $1$ (resp., $-1$), and their $u$-expansions belong to $A((u))$ (cf. Proposition \ref{En is modular}(c), \eqref{u-expansion of h(az)}, Proposition \ref{function jn} and \eqref{u-expansion of Q}). Hence the $u$-expansion of $f_{k,l}$ belongs to $A((u))$, and its leading coefficient is $(-1)^{\kappa_2}=(-1)^r$.
\end{proof}

We are now ready to prove Theorem \ref{integral basis intro}. Let us recall the statement of the theorem for the convenience of the reader.

\begin{thm}\label{integral basis in text}
If $N_{k,l}<0$, then $M_{k,l}(\Gamma_0(\n))=\{0\}$. If $N_{k,l}\ge0$,  then $f_{k,l}\in M_{k,l}(\Gamma_0(\n))_A$, and for every ring $R$ with $A\subseteq R\subseteq C$, we have
$$
M_{k,l}(\Gamma_0(\n))_R=\bigoplus_{i=0}^{N_{k,l}}R\,f_{k,l}\,j_\n^{\,i}\quad\text{and}\quad f_{k,l}j_\n^{\,i}=(-1)^r\,u^{\,l+(q-1)(N_{k,l}-i)}+\cdots .
$$
Moreover, $N_{k,l}\ge0$ for $k\ge2$. In particular, $\dim_CM_{k,l}(\Gamma_0(\n))=N_{k,l}+1$ for $k\ge2$.
\end{thm}

\begin{proof}
Let $f\in M_{k,l}(\Gamma_0(\n))$ be non-zero and $\phi:=f/f_{k,l}$. By Lemma \ref{local behaviour at cusps and elliptic points}, we have $\ord_xf\ge l$ at every regular cusp $x$ (since $\ord_xf\ge0$ and $\ord_xf\equiv l\pmod{q-1}$), and in Case (I), we have $\ord_{e_i}f\ge c_{k,l}$ (since $\ord_{e_i}f\equiv r-l\pmod{q+1}$). Therefore, by Lemma \ref{properties of fkl}, the modular function $\phi$ is holomorphic on $\Omega$ and at every cusp other than $\infty$, and $\ord_\infty\phi\ge-(q-1)N_{k,l}$. Recall that $j_\n$ is holomorphic on $\Omega$ and at every cusp other than $\infty$, and $j_\n=u^{1-q}+\cdots$ (cf. Proposition \ref{function jn}). Since the $u$-expansion of $\phi$ belongs to $C((u^{q-1}))$, by subtracting suitable multiples of $j_\n^{\,N_{k,l}},\dots,j_\n$ from $\phi$, we obtain a modular function $\psi$ with $\ord_\infty\psi\ge0$, which is holomorphic on $\Omega$ and at all cusps. Thus $\psi$ is a constant. Therefore $\phi$ is a polynomial in $j_\n$ of degree at most $N_{k,l}$. If $N_{k,l}<0$, then $\phi$ is a constant with $\ord_\infty\phi>0$, i.e., $\phi=0$, and $f=0$.

Now assume that $N_{k,l}\ge0$. By Lemma \ref{properties of fkl}, the functions $f_{k,l}j_\n^{i}$ with $0\le i\le N_{k,l}$ are holomorphic on $\Omega$ and at the cusps, and their $u$-expansions $(-1)^ru^{l+(q-1)(N_{k,l}-i)}+\cdots$ belong to $A[[u]]$. Thus they belong to $M_{k,l}(\Gamma_0(\n))$, and by the previous paragraph they span $M_{k,l}(\Gamma_0(\n))$. Since their orders of vanishing at $\infty$ are distinct, they are linearly independent. Hence the set $\{f_{k,l}j_\n^{i}:0\le i\le N_{k,l}\}$ form a basis for $M_{k,l}(\Gamma_0(\n))$.In particular $\dim_CM_{k,l}(\Gamma_0(\n))=N_{k,l}+1$. Since their leading coefficients are $\pm1$ and their orders of vanishing at $\infty$ are distinct, a linear combination $\sum_ic_if_{k,l}j_\n^{\,i}$ with $c_i\in C$ has coefficients in $R$ if and only if $c_i\in R$ for all $i$. This proves that $M_{k,l}(\Gamma_0(\n))_R=\bigoplus_iR\,f_{k,l}j_\n^{\,i}$.

Finally, we show that if $k\ge2$, then $N_{k,l}\ge0$. In Case (I), we have $N_{k,l}\ge k-2$, since $r-l\ge1-q$. In Case (II) (resp., Case (III)), we have $N_{k,l}=2l+(q+1)r$ (resp., $N_{k,l}=2l+qr$), and if $r=-1$, then $2l=k+q-1\ge q+1$. This completes the proof.
\end{proof}

We now recall the notion of a Victor Miller basis (cf. \cite[Definition 4.2]{DK2}). For $f\in M_{k,l}(\Gamma_0(\n))$ with $u$-expansion $\sum_{i\ge0}a_f(i(q-1)+l)u^{i(q-1)+l}$ at $\infty$, we define $b_f(i):=a_f(i(q-1)+l)$. A basis $f_0,f_1,\dots,f_N$ of $M_{k,l}(\Gamma_0(\n))$, where $N+1=\dim_CM_{k,l}(\Gamma_0(\n))$, is said to be a Victor Miller basis if $b_{f_j}(i)=\delta_{ij}$ for all $0\le i,j\le N$. As an immediate consequence of Theorem \ref{integral basis in text}, we obtain:

\begin{cor}\label{Victor Miller basis with coefficients in A}
Let $k\ge2$. Then there exists a Victor Miller basis for $M_{k,l}(\Gamma_0(\n))$ consisting of Drinfeld modular forms with coefficients in $A$. Moreover, this basis is a basis for the free $R$-module $M_{k,l}(\Gamma_0(\n))_R$ for any ring $R$ with $A\subseteq R\subseteq C$.
\end{cor}

\begin{proof}
Let $N:=N_{k,l}$. For $0\le j\le N$, let $g_j:=(-1)^rf_{k,l}j_\n^{N-j}$. By Theorem \ref{integral basis in text}, the functions $g_j$ have coefficients in $A$, and the $u$-expansion of $g_j$ is of the form $u^{j(q-1)+l}+\cdots$. Hence the matrix $B:=[b_{g_j}(i)]_{0\le j,i\le N}$ is an upper triangular matrix with entries in $A$ and diagonal entries $1$. In particular, $B$ is invertible over $A$. Let $B^{-1}=[\beta_{ji}]$, and $f_j:=\sum_{i=0}^N\beta_{ji}g_i$ for $0\le j\le N$. Then $b_{f_j}(i)=\delta_{ij}$ for all $0\le i,j\le N$, and $f_j$ has coefficients in $A$. Since $B$ is invertible over $A$, the set $\{f_0,\dots,f_N\}$ is a basis for $M_{k,l}(\Gamma_0(\n))_R$ by Theorem \ref{integral basis in text}. This proves the corollary.
\end{proof}
\section*{Acknowledgements}
The author was supported by the project ``Implementation of cutting-edge research and its application as part of the Scientific Center of Excellence for Quantum and Complex Systems, and Representations of Lie Algebras'', PK.1.1.10.0004, co-financed by the European Union through the European Regional Development Fund -- Competitiveness and Cohesion Programme 2021--2027.
\section*{AI disclosure}
The author used Claude (Anthropic) to check some arguments in the paper. The author takes full responsibility for all the results presented in the paper.

\bibliographystyle{plain, abbrv}

\end{document}